\documentclass[reqno, oneside, a4paper]{amsart}
\usepackage{etoolbox}
\patchcmd{\section}{\normalfont}{\normalfont\Large}{}{}
\usepackage[foot]{amsaddr}
\usepackage{comment,soul,fullpage,cancel}

\usepackage{booktabs,array,geometry}
\usepackage[dvipsnames]{xcolor}

\usepackage{graphicx} 
\usepackage{amsmath,amssymb,amsthm}
\usepackage{mathtools}
\usepackage{amsfonts}
\usepackage{physics}

\usepackage[T1]{fontenc}
\usepackage[utf8]{inputenc}
\usepackage[english]{babel}

\usepackage{kpfonts}
\usepackage{microtype}
\usepackage[abbrev, alphabetic, nobysame]{amsrefs}
\usepackage[bookmarksnumbered,linktocpage,hypertexnames=false,colorlinks=true,linkcolor=blue,urlcolor=blue,citecolor=purple,anchorcolor=green,breaklinks=true]{hyperref}

\usepackage{xcolor}
\usepackage{xspace}

\newtheorem{theorem}{Theorem}
\newtheorem{lemma}[theorem]{Lemma}
\newtheorem{conjecture}{Conjecture}
\theoremstyle{definition}
\newtheorem{definition}{Definition}
\newtheorem{remark}{Remark}
\newtheorem{example}{Problem}

\newcommand{\cQ}{\mathcal{Q}}
\newcommand{\cS}{\mathcal{S}}
\renewcommand{\epsilon}{\varepsilon}

\newcommand{\RR}{\mathbb{R}}
\newcommand{\NN}{\mathbb{N}}
\DeclareMathOperator{\sosdeg}{sosdeg}
\newcommand{\sos}{\mathrm{sos}}
\newcommand{\mom}{\mathrm{mom}}

\newcommand{\lora}{{Loraine\,64x4}\xspace}

\title{
Conjectures in Real Algebra and Polynomial Optimization \\through High Precision Semidefinite   Programming}
\author{Lorenzo Baldi {}\textsuperscript{\textdagger}}
\address{{}\textsuperscript{\textdagger} Institut für Mathematik, Goethe-Universit{\"a}t Frankfurt am Main, Robert-Mayer-Strasse 10, 60325 Frankfurt am Main, Germany}
\email{baldi@math.uni-frankfurt.de}
\author{Michal Ko\v{c}vara {}\textsuperscript{\textdaggerdbl}}
\address{{}\textsuperscript{\textdaggerdbl} School of Mathematics, University of Birmingham, Birmingham, B15 2TT, United Kingdom and Faculty of Civil Engineering, Czech Technical University in Prague, Th\'akurova 2077/7, Prague~6, Czech Republic}
\email{m.kocvara@bham.ac.uk}
\thanks{LB has been partially funded by the Deutsche Forschungsgemeinschaft (DFG, German Research Foundation) – Project
number 582983756, and by the Humboldt Research Fellowship for postdoctoral researchers. MK has been supported by the project ROBOPROX of the Czech Ministry of Education, Youth and Sports, reg.\ no.\ CZ.02.01.01/00/22\_008/0004590 co-funded by the European Union}

 \date{December 4, 2026}

\begin{document}

\begin{abstract}
    We study degree bounds for the denominator-free Positivstellens\"atze in real algebra, based on sums of squares (SOS), or equivalently the convergence rate for the moment-SOS hierarchy in polynomial optimization, from a numerical point of view. As standard semidefinite programming (SDP) solvers do not provide reliable answers in many important instances, we use the high-precision SDP solver \texttt{Loraine.jl} to support our investigation.

We study two groups of examples: problems with only asymptotic (algebraic or
geometric) convergence, for which we propose closed or approximate formulas, and
one-parameter families whose degree of finite convergence is unbounded. We relate this latter phenomenon to the degeneration of the
boundary Hessian conditions margin, and propose conjectures for the asymptotic behavior of the degree of finite convergence.
Our objective is twofold: to guide future research on effective Positivstellens\"atze, and to raise awareness of the poor performance of standard SDP solvers in such examples.

\end{abstract}
\maketitle
\section{Introduction}
    In recent years, the study of degree bounds for the representation of positive and nonnegative polynomials on (compact, basic) semialgebraic sets using sums of squares has attracted great attention, from both the theoretical \cite{prestelPositivePolynomialsHilberts2001,marshallPositivePolynomialsSums2008,Scheiderer2024} and applied \cite{lasserre2015,powersCertificatesPositivityReal2021,theobaldRealAlgebraicGeometry2024} points of view. On the one hand, this topic presents challenges typical of real algebra and geometry, not observed over algebraically closed fields: we will discuss how the degree of the representation, a discrete and algebraic invariant, depends on continuous, metric properties. On the other hand, these degree bounds give information on the performance of the moment--sum-of-squares (moment-SOS) hierarchy in polynomial optimization (see Section~\ref{sec:POP}).

    We perform a computational study of such degree bounds. Our objective is twofold:
    \begin{enumerate}
        \item identify the continuous parameters which govern the representation degree; and
        \item propose quantitative conjectures on how these parameters affect the representation degree.
    \end{enumerate}
    We use a high-precision numerical semidefinite programming (SDP) solver, \texttt{Loraine.jl}, to find sums of squares representations in several explicit examples in small degree and number of variables. Despite the initial instances being so small, the standard SDP solvers have a surprisingly bad performance on them, and systematically lead to wrong conclusions from the analysis of their output.
    
    In Section~\ref{sec:conjqualitative}, we propose a general qualitative conjecture on the sufficient parameters for an upper bound governing the representation degree, when regularity conditions at the zeros of the nonnegative polynomial, known as \emph{boundary Hessian conditions} \cite{marshallRepresentationsNonnegativePolynomials2006}, are satisfied. This conjecture generalizes the seminal results by Prestel \cite{Prestel2002,prestelPositivePolynomialsHilberts2001}, dealing with the representation degree of strictly positive polynomials, and by Kriel and Schweighofer \cite{krielExactnessLasserreRelaxations2019a}, who extended Prestel's result to nonnegative polynomials with finitely many isolated zeros in the interior of the semialgebraic set.

    When the polynomial is strictly positive, there is a rich literature on computing upper bounds for the representation degree: see e.g. the research works \cite{schweighoferComplexitySchmudgensPositivstellensatz2004,nieComplexityPutinarsPositivstellensatz2007,laurentEffectiveVersionSchmudgens2023,baldiDegreeBoundsPutinars2024,bachExponentialConvergenceSumSquares2023,baldiLojasiewiczInequalitiesEffective2025} and the survey \cite{laurentOverviewConvergenceRates2026}. Research in this area culminated in a series of results obtained with extensive use of generative AI claiming general upper bounds which are sharp in the worst case \cite{blomenhoferOptimalDegreeBounds2026}. Part of their results were also influenced by the computations performed in this manuscript.
    
    We however notice that, given a special polynomial $f$, it is unclear how the moment-SOS hierarchy will perform. Moreover, for nonnegative polynomials \emph{with zeros} no general effective upper bounds on the representation degree are known, and the only (to our best knowledge) example studied in a quantitative way can be found in \cite{doi:10.1137/24M1645942}. We also remark that such example is univariate. We then propose our conjecture to stimulate research in this direction. Our computational analysis of several examples, see Sections~\ref{sec:algebraic_conv}--\ref{sec:large_finite}, explains the necessity of considering certain continuous parameters in our qualitative conjecture. Moreover, based on our high-precision computations, we make several quantitative conjectures (listed in  Section~\ref{sec:conjquantitative}) to guide future research on the topic.
   
    \subsubsection*{Applications to polynomial optimization}
    As previously mentioned, there is a deep connection between the representation degree of positive and nonnegative polynomials, and the moment-SOS hierarchy in polynomial optimization, whose aim is to compute a sequence of lower approximations of the global minimum of a polynomial function on a basic closed semialgebraic set. This line of research was initiated by Lasserre \cite{lasserreGlobalOptimizationPolynomials2001b} and Parrilo \cite{parriloSemidefiniteProgrammingRelaxations2003a}, by applying seminal results by Schm{\"u}dgen \cite{schmudgenKmomentProblemCompact1991a} and Putinar \cite{putinarPositivePolynomialsCompact1993a}. We refer the reader to Section~\ref{sec:POP} for more details on polynomial optimization.
    
    On the one hand, the representation degree for (strictly) positive polynomials governs the \emph{asymptotic convergence} of the hierarchy, see Lemma~\ref{lem:sosdeg_error}. On the other hand, the representation degree for nonnegative polynomials with zeros gives the order of \emph{finite convergence}, a situation which happens generically under regularity assumptions on the minimizers, see Theorem~\ref{thm:BHC}.
    One of the goals of our detailed computational study in Sections~\ref{sec:algebraic_conv}--\ref{sec:large_finite} is to provide to the polynomial optimization community a detailed list of examples, where either no finite convergence occurs, or where finite convergence happens at an arbitrarily large order of the hierarchy. We provide precise conjectures for the representation degree in all our examples. This is possible only because we use a high-precision semidefinite solver, \texttt{Loraine.jl}, and it is the first list of this type available in the literature.

\subsubsection*{Benchmarking of SDP solvers}
A further contribution of the paper is an illustration of the limitations of
standard double-precision SDP software in solving problems arising from the
moment-SOS hierarchy. Standard SDP benchmarks, such as SDPLIB~\cite{borchers1999sdplib} and the benchmarks maintained by Mittelmann~\cite{dimacs,mittelmannbench},
compare solvers mainly by solvability, as reported by the solvers, and by CPU time. However, even for small-dimensional polynomial problems,
numerical ill-conditioning can lead to substantial errors in the computed bounds
and, more seriously, to apparently plausible but incorrect convergence of the
relaxations. We demonstrate in Section~\ref{sec:hp} that standard solvers can
either stagnate or exhibit false convergence, producing misleading conclusions
about the asymptotic convergence rate. By contrast, the use of high-precision
arithmetic in \texttt{Loraine.jl} allows us to distinguish genuine convergence
behavior from numerical artifacts and to formulate precise conjectures supported
by reliable computational evidence.

SDP relaxations from the moment-SOS hierarchy are often badly conditioned. They
can fail strict complementarity or nondegeneracy~\cite{alizadeh1997complementarity},
standard constraint qualification, or be close to being infeasible or unbounded~\cite{drusvyatskiy2017many,permenter2018partial}. In such cases, double precision solvers based on the
interior-point algorithm can terminate with objective values that are
far from the true ones while still reporting success or ``near optimality''. This was first
observed for a one-dimensional polynomial problem by Waki, Nakata and
Muramatsu~\cite{waki2012strange}, who also showed that the multiple-precision
solver SDPA-GMP~\cite{nakata2010numerical} recovers the correct values.
A systematic study of these failure modes on high-order moment-SOS relaxations,
together with an empirical effective condition number proposed as a warning
indicator, is given in~\cite{kocvara2026}.
    
\subsubsection*{Organization of the manuscript} In Section~\ref{sec:preliminaries}, we discuss the preliminary notations and results and present our conjectures. Section~\ref{sec:conjqualitative} contains the necessary background in real algebra, and our qualitative conjecture on the upper degree bound for sums of squares representations in terms of the distance from the boundary Hessian conditions. Section~\ref{sec:POP} discusses the applications to polynomial optimization techniques. Section~\ref{sec:numerical_setup} contains the numerical setup for our high-precision computations, allowing us to give precise quantitative conjectures in Section~\ref{sec:conjquantitative}.

The next sections report in detail our high-precision computations in several types of examples. In Section~\ref{sec:algebraic_conv}, we study examples where there is an asymptotic \emph{algebraic} convergence of the moment-SOS hierarchy, see Definition~\ref{def:rate}. Section~\ref{sec:sm} relates algebraic convergence with the presence of singular minimizers, while Section~\ref{sec:ti} deals with transversal intersections. Our results are summarized in Section~\ref{sec:algebraic_conv_table}. In Section~\ref{sec:geometric_conv} we present a special example, where we observe \emph{geometric} convergence of the moment-SOS hierarchy (see Definition~\ref{def:rate}). In Section~\ref{sec:large_finite}, we present examples where there is an arbitrarily large finite convergence of the moment-SOS hierarchy. First, in Section~\ref{sec:numerical_results}, we present our conjectured exact formulas and the numerical results for such examples. Then, in Section~\ref{sec:BHC_conditioning}, we analyze, in relation to Conjecture~\ref{conj:qualitative}, the conditioning of the problems studied.

Finally, in Section~\ref{sec:hp} we explain in detail why using high-precision SDP solvers is necessary to perform our investigations.

\section{Preliminaries and conjectures}
\label{sec:preliminaries}
\subsection{Degree upper bounds from distance to boundary Hessian conditions.}
    \label{sec:conjqualitative}
    \subsubsection*{Sums of squares representations} Let $\RR[\vb x] = \RR[x_1, \dots , x_n]$ be the ring of polynomials in $n$ variables, and $\RR[\vb x]_{\le k}$ the vector space of polynomials of degree at most $k$. We denote by $\Sigma^2 = \Sigma \RR[\vb x]^2 \subset \RR[\vb x]$ the convex cone of sums of squares. For $g_1, \dots , g_m \in \RR[\vb x]$, the \emph{quadratic module} generated by $g_1, \dots , g_m$ is defined as
\[
    Q = \cQ(\vb g) = \cQ(g_1, \dots , g_m) \coloneqq \Sigma^2 + \Sigma^2 \cdot g_1 + \dots + \Sigma^2 \cdot g_m.
\]
This is a convex cone inside $\RR[\vb x]$, whose polynomials are by definition nonnegative on the basic closed semialgebraic set defined by $g_1, \dots , g_m$, namely:
\[
    S = \cS(\vb g) = \cS(g_1, \dots , g_m) \coloneqq \{ \, \xi \in \RR^n \mid g_i(\xi) \ge 0 \text{ for } i=1, \dots , m \,\}.
\]
A quadratic module $Q$ is called \emph{Archimedean} if, for every $f \in \RR[\vb x]$, there exists $n \in \NN$ such that $n - f \in Q$. Alternatively, $Q$ is Archimedean if and only if there exists $f \in Q$ such that $\cS(f)$ is compact; see, e.g., \cite{marshallPositivePolynomialsSums2008,Scheiderer2024}. In particular, if $Q = \cQ(\vb g)$ is Archimedean then $\cS(\vb g)$ is compact. Archimedean quadratic modules are important because every (strictly) positive polynomial on $\cS(\vb g)$ belongs to $Q$, i.e., admits a denominator-free representation which witnesses explicitly its nonnegativity. This result, known as \emph{Putinar's Positivstellensatz}, has been generalized to classes of nonnegative polynomials with zeros, see \cite[Ch.~6]{Scheiderer2024} and references therein. In the following, we focus on nonnegative polynomials satisfying the so-called \emph{boundary Hessian conditions} \cite{marshallRepresentationsNonnegativePolynomials2006}.

\begin{definition}
    \label{def:BHC} Let $f \ge 0$ on $S(\vb g)$. We denote by $Z = \{\xi \in \RR^n \colon f(\xi) = 0\}\cap \cS(\vb g)$ the zero set of $f$ in $\cS(\vb g)$. For $z\in Z$, we denote the active set of inequalities by $I_z=\{\, i \colon g_i(z)=0 \, \}$. We say that $f$ satisfies the \emph{boundary Hessian conditions} (BHC) with respect to $\vb g$ if, for all $z \in Z$ there exist $0\le k \le n$ and $J_z \coloneqq \{\, j_1 < \dots < j_k \, \} \subset I_z$ such that:
    \begin{enumerate}
        \item $\nabla g_{j_1}(z) , \dots ,  \nabla g_{j_k}(z)$ are linearly independent; 
        \item there exists $\lambda_j(J_z)>0$ such that $\nabla f(z)= \sum_{j\in J_z}\lambda_j(J_z)\nabla g_j(z)$; and
        \item $\nabla^2 L (z)$, i.e. the Hessian at $z$  of the Lagrangian $ L = f -  \sum_{j\in J_z}\lambda_j(J_z) g_j$, is positive definite when restricted to the orthogonal complement of $\nabla g_{j_1}(z) , \dots ,  \nabla g_{j_k}(z)$.
    \end{enumerate}
\end{definition}

The BHC are important because they guarantee membership in the quadratic module even when $f$ has zeros on $\cS(\vb g)$, where Putinar’s Positivstellensatz does not apply. This is the content of the following theorem by Marshall.
\begin{theorem}[{\cite{marshallRepresentationsNonnegativePolynomials2006}}]
    \label{thm:BHC}
   Assume that $\cQ(\vb g)$ is Archimedean, and let $f \ge 0$ on $\cS(\vb g)$ satisfy the BHC. Then $f \in \cQ(\vb g)$.
\end{theorem}

\subsubsection*{Degree bounds} In the following, we set $g_0 \coloneqq 1$ for convenience of notation. In this article we are interested in complexity aspects of the representations of $f \in \cQ(\vb g)$. To study this problem,
we define the \emph{truncated quadratic module} $\cQ_d(\vb g)$ at degree $d\in \mathbb{N}$ as
\[
    \cQ_d(\vb g) \coloneqq \left\{ \, \sum_{i=0}^m \sigma_i g_i \in \cQ(\vb g) \mid \sigma_i \in \Sigma, \ \deg(\sigma_i g_i) \le d \text{ for }i =0, \dots , m \, \right\} \subset \cQ_{d+1}(\vb g) \subset Q.
\]
Clearly we have $Q = \cQ(\vb g) = \bigcup_{d\in \mathbb{N}}\cQ_d(\vb g)$. However, in the Archimedean case and for $\cS(\vb g)$ of dimension at least two, for given $k \in \mathbb{N}$ in general there does not exist $d \in \NN$ such that $Q \cap \RR[\vb x]_{\le k} \subset \cQ_d(\vb g)$ \cite{scheidererNonexistenceDegreeBounds2005a}. This means that there exist families of polynomials of bounded degree in the quadratic module, such that the degree needed for a sums of squares representation becomes arbitrarily large in this family. In such a case, we say that the Archimedean quadratic module is \emph{not stable}: we refer to \cite{Scheiderer2024} or \cite[Sec.~6]{baldiDegreeBoundsPutinars2024} for more details on the (non-)stability property.

We then define the function
\[
    \sosdeg = \sosdeg_{\vb g} \colon Q \longrightarrow \NN, \quad f \longmapsto \min \{ \, d\in \NN \colon f \in \cQ_d(\vb g) \, \}.
\]
The previous discussion says that $\sosdeg(f)$ cannot be upper bounded, in general, solely in terms of $n, \vb g$, and $\deg(f)$. On the contrary, one needs to take into account also continuous invariants of $f$ to find such an upper bound in the Archimedean case.  When $f>0$, $\sosdeg(f)$ can be upper bounded in terms of $\norm{f}, f_{\min} \coloneqq \min_{\xi \in S} f(\xi)$ and $\deg f$ \cite{prestelPositivePolynomialsHilberts2001,Prestel2002}. For $f \ge 0$ with finitely many zeros in the interior of $\cS(\vb g)$, this result has been generalized in \cite{krielExactnessLasserreRelaxations2019a}. In the following, we propose a further generalization of this result.

Let $f \ge 0$ on $\cS(\vb g)$ satisfying the BHC. We discuss quantitative parameters determining how far the BHC are from being violated. Notice that the BHC imply that $Z$ consists of finitely many points. For $z\in Z$ and $J\subset I_z$, let $A_J$ have columns $\nabla g_j(z)$, $j\in J$. Call $J$
\emph{admissible} if $A_J$ has full column rank and
$\nabla f(z)=\sum_{j\in J}\lambda_j(J)\nabla g_j(z)$ with all $\lambda_j(J)>0$. We define $\mathcal J_z = \{ J \colon J \text{ is admissible}\}$. Let
$H_J=W_J^{\!\top}\nabla^2\bigl(f-\sum_{j\in J}\lambda_j(J)g_j\bigr)(z)\,W_J$, where the columns of
$W_J$ form an orthonormal basis of $\ker A_J^{\!\top}$. For $J\in\mathcal J_z$ define
\[
    \beta_{\mathrm{LICQ}}(J)=\sigma_{\min}(A_J),\qquad
    \beta_{\mathrm{SC}}(J)=\frac{\min_{j\in J}\lambda_j(J)}{\norm{f}_1},\qquad
    \beta_{\mathrm{SOSC}}(J)=\frac{\lambda_{\min}(H_J)}{\norm{f}_1},\qquad
    \beta_{\mathrm{slack}}(z)=\min_{i\notin I_z}g_i(z),
\]
where a minimum over an empty set is $+\infty$, and
\[
    \beta_{\mathrm{BHC}}(f;\vb g)=\min\Bigl\{1,\ \min_{z\in Z}\max_{J\in\mathcal J_z}
    \min\bigl\{\beta_{\mathrm{LICQ}}(J),\beta_{\mathrm{SC}}(J),\beta_{\mathrm{SOSC}}(J),
    \beta_{\mathrm{slack}}(z)\bigr\}\Bigr\},
\]
with $\max_\varnothing=0$. We call $\beta_{\mathrm{BHC}}(f;\vb g)$ the \emph{BHC margin} and
$\kappa_{\mathrm{BHC}}(f;\vb g)=1/\beta_{\mathrm{BHC}}(f;\vb g)\in[1,\infty]$ the \emph{BHC conditioning} of $f$. Notice that $\kappa_{\mathrm{BHC}}(cf;\vb g)=\kappa_{\mathrm{BHC}}(f;\vb g)$ for all $c>0$.

Following Kriel and Schweighofer \cite{krielExactnessLasserreRelaxations2019a}, we also introduce the polynomial
\[
    u_Z(x)=\prod_{z\in Z}\|x -z\|_2^2 \in \RR[\vb x],
\]
with $u_{\varnothing}=1$, and the BHC imply that there exists $\gamma >0$ such that
\[
    f(x)\geq \gamma u_Z(x)
    \qquad\text{for all }x\in S(g).
\]
We are now ready to state our qualitative conjecture.

\begin{conjecture}
\label{conj:qualitative}
Fix $\vb g=(g_1,\ldots,g_m)$ such that $Q(\vb g)$ is Archimedean and $S(\vb g)\neq\varnothing$. There exists a function $\Phi_g$, with values in $\NN$ and nondecreasing in each argument, such that
\[
    \sosdeg_{\vb{g}}(f)
    \leq
    \Phi_{\vb g}\bigl(
        d, M, N,\rho^{-1},\gamma^{-1}, \kappa
    \bigr)
\]
for every polynomial $f \ge 0$ on $\cS(\vb g)$ satisfying the BHC and such that:
\begin{itemize}
    \item $\deg(f) \le d$;
    \item $\norm{f}_1 \le M$;
    \item $\#Z = \# \{ \, \xi \in \cS(\vb g) \colon f(\xi) = 0 \, \} \cap \cS(\vb g) \le N$;
    \item $\min_{z_i \neq z_j \in Z} \norm{z_i-z_j}_2 \ge \rho$;
    \item $f(\xi)\geq \gamma u_Z(\xi)$ for all $\xi\in \cS(\vb g)$;
    \item $\kappa_{\mathrm{BHC}}(f;\vb g) \le \kappa$.
\end{itemize}
\end{conjecture}
When the polynomial $f$ is strictly positive or has zeros in the interior of the semialgebraic set, this conjecture generalizes \cite[Th.~31]{krielExactnessLasserreRelaxations2019a}.

In addition to its natural intrinsic interest in real algebra, the research direction suggested in Conjecture~\ref{conj:qualitative} is also motivated by the study of convergence rates in polynomial optimization, as we explain in the next section.

\subsection{Polynomial Optimization}\label{sec:POP}
We refer the reader to \cite{lasserre2015,theobaldRealAlgebraicGeometry2024} for more details on Polynomial Optimization and its applications, and to \cite{marshallPositivePolynomialsSums2008,Scheiderer2024} for its more theoretical aspects.
Consider the Polynomial Optimization Problem (POP)
\begin{equation}\label{eq:POP}
\begin{aligned}
  & \min_{\xi\in\mathbb{R}^n} f(\xi)\\
  &   \mbox{subject to } g_i(\xi) \geq 0, \ i=1,\ldots,m\,
\end{aligned}
\end{equation}
where $f$, $g_1, \dots, g_m \in \RR[\vb x]$. 

Global optimization problems of the form \eqref{eq:POP} are too difficult to solve exactly. Based on the observation that $ f_{\min} \coloneqq \min_{\xi \in \cS(\vb g)} f(\xi) = \sup \{ \, \vartheta \in \RR \colon f - \vartheta \ge 0 \text{ on } \cS(\vb g)\,\}$ Lasserre \cite{lasserreGlobalOptimizationPolynomials2001b} and Parrilo \cite{parriloSemidefiniteProgrammingRelaxations2003a} introduced sequences $(f_{\sos, \omega})_{\omega \in \NN}$, $(f_{\mom, \omega})_{\omega \in \NN}$ of tractable lower approximations of $f_{\min}$, defined as
\begin{align*}
    f_{\sos, \omega} &\coloneqq \sup \{ \, \vartheta \in \RR \mid f - \vartheta \in \cQ_{2\omega}(\vb g) \, \} \le f_{\sos, \omega+1} \le f_{\min} \\
    f_{\mom, \omega} &\coloneqq \inf \{ \, L(f) \in \RR \mid L \in \cQ_{2\omega}(\vb g)^{\vee}, \ L(1) = 1 \, \} \le f_{\mom, \omega+1} \le f_{\min} 
\end{align*}
where $\cQ_{2\omega}(\vb g)^{\vee} \coloneqq \{ \, L \in \mathrm{Hom}_{\RR}(\RR[\vb x]_{\le 2\omega}, \RR) \colon L(g) \ge 0 \text{ for all } g \in \cQ_{2\omega}(\vb g) \, \}$ is the dual convex cone. For every $\omega$, the pair $(f_{\sos, \omega}, f_{\mom, \omega})$ is a pair of dual convex semidefinite optimization problems, called \emph{moment--sum-of-squares (moment-SOS) hierarchy}. For instance, identifying $\mathrm{Hom}_{\RR}(\RR[\vb x]_{\le 2\omega}, \RR) \cong \RR^{N(\omega)}$ by choosing a dual monomial basis, one can explicitly rewrite $f_{\mom, \omega}$ as:
\begin{equation}\label{eq:moment}
\begin{alignedat}{2}
f_{\mom, \omega}={}&\mathrlap{\inf_{y\in\mathbb{R}^{N(\omega)}}\ L_y(f)}\\
&\text{subject to}\quad && M_\omega(y) \succeq 0,\\
& && M_{\omega-\nu_i}(g_iy)\succeq 0,\quad i=1,\ldots,m,\\
& && y_0 = 1,
\end{alignedat}
\end{equation}
where $L_y$ is the Riesz functional, $M_\omega(y)$ is the \emph{moment matrix} of $y$, and $M_{\omega-\nu_i}(g_iy)$ are the \emph{localizing matrices} associated with $y$ and the polynomials $g_i$ (where we set $\nu_i = \lceil\text{deg} (g_i)/2\rceil$). These are the matrices associated to the bilinear forms $(h_1, h_2) \mapsto L_y(h_1 h_2)$ and $(h_1, h_2) \mapsto L_y(g_i h_1 h_2)$, respectively, where the $h_i$'s are polynomials of appropriately bounded degree.

There is a well-known relationship between the function $\sosdeg$ introduced in Section~\ref{sec:conjqualitative} and the error $f_{\min} - f_{\sos, \omega}$.
\begin{lemma}
    \label{lem:sosdeg_error}
    Using the above notation, and assuming that $\sup=\max$ in the definition of $f_{\sos, \omega}$, we have $f_{\min} - f_{\sos, \omega} \le \epsilon$ if and only if $\sosdeg((f - f_{\min})+\epsilon) \le 2\omega$.
\end{lemma}
\begin{proof}
    $f_{\min} - f_{\sos, \omega} \le \epsilon \iff f - f_{\min} + \epsilon \in \cQ_{2\omega}(\vb g) \iff \sosdeg((f - f_{\min})+\epsilon) \le 2\omega$. 
\end{proof}
The assumption that $\sup=\max$ in the definition of $f_{\sos, \omega}$ is almost always satisfied in practice: it holds true e.g. when $\cS(\vb g)$ is full dimensional, or when $\vb g$ contains an explicit ball constraint. We refer the reader to \cite{baldiExactMomentRepresentation2024} and references therein for more details. When the supremum is not attained in the definition of $f_{\sos, \omega}$, we only have the implications
\[
    f_{\min} - f_{\sos, \omega} < \epsilon \implies \sosdeg((f - f_{\min})+\epsilon) \le 2\omega \implies f_{\min} - f_{\sos, \omega} \le \epsilon.
\]

If $\cQ(\vb g)$ is Archimedean, it has been shown in \cite{joszStrongDualityLasserres2016} and \cite[Lem.~5.8]{baldiEffectivePutinarsPositivstellensatz2023} that we have strong duality, i.e., that $f_{\sos, \omega} = f_{\mom, \omega}$ for all $\omega \in \NN$ sufficiently large. In this case, we simply write
\[
    f_{\omega} \coloneqq f_{\sos, \omega} = f_{\mom, \omega}.
\]
Strong duality holds true also in the case $\cS(\vb g)$ has nonempty interior, and in other more general cases \cite{baldiExactMomentRepresentation2024}. These results show that strong duality holds true in most concrete examples, and in the following we are going to assume implicitly that it holds to simplify the discussion.

If $\cQ(\vb g)$ is Archimedean, it follows from Putinar's Positivstellensatz \cite{putinarPositivePolynomialsCompact1993a} and Lemma~\ref{lem:sosdeg_error} that there is a monotone convergence $\lim_{\omega \to \infty} f_{\sos, \omega} = \lim_{\omega \to \infty} f_{\mom, \omega} = f_{\min}$.
We recall also that Theorem~\ref{thm:BHC} implies the \emph{finite convergence} of the hierarchy, i.e., $f_{\sos, \omega} = f_{\min}$ for all $\omega \ge \lceil\sosdeg(f-f_{\min})/2\rceil$, when the BHC are satisfied for $f-f_{\min}$. See also \cite{nie_optimality_2014}, where the BHC are interpreted in terms of classical constraint qualification conditions in optimization (discussed, e.g., in \cite{nocedal-wright}): \emph{Linear Independence Constraint Qualification} (LICQ), \emph{Strict Complementarity} (SC), \emph{Second Order Sufficiency Conditions} (SOSC).

The BHC are also known to hold \emph{generically} \cite{nie_optimality_2014,marshallRepresentationsNonnegativePolynomials2006}, and we recall that they also imply the so-called \emph{flat truncation criterion} to test the finite convergence \cite{baldiExactMomentRepresentation2024}. Finally, we remark that no estimate on the order of finite convergence is known in general, and that Conjecture~\ref{conj:qualitative} suggests the parameters which should play a key role in the estimate of such an order.

If the BHC are not satisfied, the problem may (or may not) exhibit only asymptotic convergence. We then introduce the following definitions.
\begin{definition}\label{def:rate}
Assume that $f_\omega<f_{\min}$ for all $\omega$.
	We say that, for problem (\ref{eq:POP}), the moment-SOS hierarchy \emph{converges
		algebraically with rate $r>0$} if
	\begin{equation}\label{eq:rate_alg}
	f_{\min} - f_\omega \leq c\,\omega^{-r}, \quad \omega = \omega_0,\omega_0+1,\ldots
	\end{equation}
    and \emph{geometrically with parameter $\eta > 1$} if
	\begin{equation}\label{eq:rate_geo}
	f_{\min} - f_\omega \leq c\,\eta^{-\omega}, \quad \omega = \omega_0,\omega_0+1,\ldots
	\end{equation}
	for some constants $\omega_0 \in \NN$  and $c>0$.
\end{definition}

\begin{remark}
	Both cases of Definition~\ref{def:rate} differ from the standard definition
	of convergence order in nonlinear optimization
	(see, e.g., \cite[Chap.~9.1]{ortega-rheinbold}).
\end{remark}

    \begin{definition}\label{def:step}
    Assume that $f_\omega<f_{\min}$ for all $\omega$.
    For a sequence $\{f_\omega\}$ of optimal values of relaxations
    we define the \emph{step ratio $r_\omega$} as the ratio of successive errors:
    \[
        r_\omega := \frac{f_{\min} - f_{\omega}}{f_{\min} - f_{\omega-1}}.
    \]
    \end{definition}

	For \emph{algebraic} convergence, the step ratio satisfies
	\[
	r_\omega
	= \frac{\omega^{-r}}{(\omega-1)^{-r}} \nearrow 1
	\quad\text{as } \omega\to\infty
	\]
	for every $r>0$, so the hierarchy is always Q-sublinear in the standard
	sense, regardless of~$r$. In this article, \emph{convergence rate} $r$
	always refers to \eqref{eq:rate_alg}; the convergence is sublinear in the
	sense of Definition~\ref{def:rate} when $0 < r < 1$.
	For \emph{geometric} convergence, the step ratio satisfies
	\[
	r_\omega
	\;\to\; \eta^{-1} =: r_\infty \;\in\; (0,1]
	\quad\text{as } \omega\to\infty,
	\]
	so the hierarchy is Q-linear in the standard sense with \emph{asymptotic
		convergence factor} $r_\infty = 1/\eta$ when $r_\infty \;\in\; (0,1)$.

\subsection{Numerical setup}

\label{sec:numerical_setup}
All numerical experiments were performed in the Julia/JuMP environment \cite{LDGHLV23}.
To generate moment relaxations and the corresponding SDP problems, we used the package
SumOfSquares.jl\footnote{\url{https://github.com/jump-dev/SumOfSquares.jl}}.
To solve the SDP problems \eqref{eq:moment} we use the software
Loraine.jl\footnote{\url{https://github.com/kocvara/Loraine.jl}} \cite{loraine}.
The code uses extended-precision arithmetic provided by
MultiFloats.jl\footnote{\url{https://github.com/dzhang314/MultiFloats.jl}}.
In addition to the Julia standard {\tt Float64} type, it defines the types {\tt Float64x[n]} with $n=2,\ldots,8$.
The results in this paper were obtained by {\tt Loraine.jl} running in {\tt Float64x4} extended precision. In the remainder of the paper, we will refer to this configuration as \lora. The necessity of using a solver with extended-precision arithmetic is explained in Section~\ref{sec:hp}.

The stopping parameter for \lora is set to $\tau_{\rm lor} = 10^{-14}$. That is, the solver stops with the message ``Optimal solution found'' when all the following DIMACS stopping criteria \cite{dimacs} are below $\tau_{\rm lor}$.

To define the DIMACS criteria, we introduce a general SDP
problem
\begin{equation}\label{eq:SDP1}
\begin{alignedat}{2}
&\mathrlap{\min_{y\in\mathbb{R}^n,\,S\in{\mathbb S}^m}\ c^{\!\top} y}\\
&\text{subject to}\quad && {\mathcal A}(y) - B - S = 0,\\
& && S\succeq 0.
\end{alignedat}
\end{equation}
Let $X$ denote the corresponding Lagrangian multiplier and let ${\mathcal
A}^*(\cdot)$ denote the adjoint operator to ${\mathcal A}(\cdot)$. 
DIMACS error measures are defined as:
\begin{alignat*}{3}
  \mbox{err}_1 &= \frac{\|{\mathcal A}^*(X) - c\|}{1+\|c\|}, &\quad
  \mbox{err}_2 &= \max\left\{0,\frac{-\lambda_{\rm min} (X)}{1+\|c\|}\right\}, &\quad
  \mbox{err}_3 &= \frac{\|{\mathcal A}(y) - B - S\|}{1+\|B\|},\\
  \mbox{err}_4 &= \max\left\{0,\frac{-\lambda_{\rm min} (S)}{1+\|B\|}\right\}, &\quad
  \mbox{err}_5 &= \frac{\langle B,X\rangle - c^{\!\top} y}{1+|\langle B,X\rangle| +|c^{\!\top} y|}, &\quad
  \mbox{err}_6 &= \frac{\langle S,X\rangle }{1+|\langle B,X\rangle| +|c^{\!\top} y|}.
\end{alignat*}
\subsection{Quantitative conjectures}
\label{sec:conjquantitative}
    Based on Sections~\ref{sec:algebraic_conv}--\ref{sec:large_finite}, we hereafter summarize our quantitative conjectures. These conjectures should serve as guidelines to quantitatively understand the qualitative upper bound proposed in Conjecture~\ref{conj:qualitative}.
    \begin{conjecture}[see Problems~\ref{p4}--\ref{p8}]
        Assume that $g_1, g_2 \in \RR[\vb x]$ intersect transversally at $z \in \RR^n$, that $g_j(z) > 0$ for all $j>2$, and that $\cQ(\vb g) = \cQ(g_1, g_2, \dots)$ is Archimedean. Then $\sosdeg_{\vb g}(g_1g_2 +\epsilon) = \Theta\left({\epsilon^{-1/4}}\right)$ as $\epsilon \to 0$.
    \end{conjecture}
    Notice that results in \cite{blomenhoferOptimalDegreeBounds2026} imply directly the upper bound $O\left({\epsilon^{-1/4}}\right)$. It would however be interesting to understand the lower bound, and also to have a direct proof of the upper bound in this special case.
    
    Problem \ref{p9} is special, as it is the only one in which we observe geometric convergence. For the remaining problems, we have the following conjecture.
    \begin{conjecture}
        For $\epsilon > 0$, consider a one-parameter family of polynomials $f^{(\epsilon)}$, nonnegative on $\cS(\vb g)$ and satisfying the BHC, such that $\lim_{\epsilon\to 0} \kappa_{\mathrm{BHC}}(f^{(\epsilon)}; \vb g) = +\infty$. Then there exists $a>0$ depending on the family such that $\sosdeg_{\vb g}(f^{(\epsilon)}) = O(\kappa_{\mathrm{BHC}}(f^{(\epsilon)} ; \vb g)^a)$ as $\epsilon \to 0$.
    \end{conjecture}
    More precisely, for Problems \ref{p10}(a)--(c), \ref{p11}(a)--(c), and \ref{p14}\footnote{We remark that for Problem~\ref{p14} the dependence on $\epsilon$ is on the constraints and not on the objective function (unlike for all the other problems).}, we conjecture that $a=1/4$ is optimal; for Problem \ref{p12}, we conjecture that $a = 1/3$ is optimal; and finally for Problem \ref{p13}, we conjecture  that $a=1/2$ is optimal.

\section{Algebraic convergence}
\label{sec:algebraic_conv}
In the remainder of the paper, $f_\omega$ denotes the optimal value of the relaxation of order $\omega$ of the moment-SOS hierarchy, as computed by \lora.
\subsection{Singular minimizers}\label{sec:sm}
The problems in this group do not satisfy LICQ, one of the sufficient conditions for finite convergence. 
\begin{example}\label{p1}
Consider the region bounded by the curve $y^2 = x^3$ and the unit circle
    \[
	\min_{x,y}\ x \quad \text{s.t.} \quad x^3 - y^2\ge 0,\  1-x^2-y^2\geq 0.
    \tag{P\ref{p1}}
	\]
\end{example}
\begin{example}\label{p2}
Replacing the unit disk by the half-plane $x \le 1$ gives
	\[
	\min_{x,y}\ x \quad \text{s.t.} \quad x^3 - y^2\ge 0,\  1-x\geq 0.
    \tag{P\ref{p2}}
	\]
\end{example}

\subsubsection*{Numerical results}
For both problems, we obtained exactly the same sequence $\{f_\omega\}_{\omega=2}^{15}$, presented in Table~\ref{tab:prob1}.
\begin{table}[h]
	\centering
\begin{tabular}{cc@{\qquad\qquad}cc}
	\toprule
	$\omega$ & $f_\omega$ & $\omega$ & $f_\omega$ \\
	\midrule
	2  & $-3.33333333333331\times10^{-1}$ &  9 & $-3.92156862745097\times10^{-3}$ \\
	3  & $-6.66666666666658\times10^{-2}$ & 10 & $-3.09597523219812\times10^{-3}$ \\
	4  & $-2.85714285714281\times10^{-2}$ & 11 & $-2.50626566416038\times10^{-3}$ \\
	5  & $-1.58730158730159\times10^{-2}$ & 12 & $-2.07039337474118\times10^{-3}$ \\
	6  & $-1.01010101010101\times10^{-2}$ & 13 & $-1.73913043478261\times10^{-3}$ \\
	7  & $-6.99300699300699\times10^{-3}$ & 14 & $-1.48148148148148\times10^{-3}$ \\
	8  & $-5.12820512820512\times10^{-3}$ & 15 & $-1.27713920817166\times10^{-3}$ \\
	\bottomrule
\end{tabular}
	\caption{Problems \ref{p1} and \ref{p2}, objective function values computed by \lora.}
	\label{tab:prob1}
\end{table}

\subsubsection*{Analysis and exact formulas}
Observe that all computed values in Table~\ref{tab:prob1} agree, to the prescribed precision, with simple fractions: $f_2=-1/3$, $f_3=-1/15$,
$f_4=-1/35$, \ldots\ 
To analyze the decay, we use the step ratio $r_\omega$ of Definition~\ref{def:step}, shown in Table~\ref{tab:prob1a}.
\begin{table}[h]
	\centering
	\begin{tabular}{cccc}
		\toprule
		$\omega$ & computed $r_{\omega}$ & $(2\omega-5)/(2\omega-1)$ & difference \\
		\midrule
		3  & $1.99999999999999\times10^{-1}$ & $2.00000000000000\times10^{-1}$ & $1.00\times10^{-15}$ \\
		4  & $4.28571428571427\times10^{-1}$ & $4.28571428571429\times10^{-1}$ & $2.00\times10^{-15}$ \\
		5  & $5.55555555555566\times10^{-1}$ & $5.55555555555556\times10^{-1}$ & $1.00\times10^{-14}$ \\
		6  & $6.36363636363635\times10^{-1}$ & $6.36363636363636\times10^{-1}$ & $1.00\times10^{-15}$ \\
		7  & $6.92307692307692\times10^{-1}$ & $6.92307692307692\times10^{-1}$ & $0.00\times10^{0}$ \\
		8  & $7.33333333333332\times10^{-1}$ & $7.33333333333333\times10^{-1}$ & $1.00\times10^{-15}$ \\
		9  & $7.64705882352940\times10^{-1}$ & $7.64705882352941\times10^{-1}$ & $1.00\times10^{-15}$ \\
		10 & $7.89473684210523\times10^{-1}$ & $7.89473684210526\times10^{-1}$ & $3.00\times10^{-15}$ \\
		11 & $8.09523809523809\times10^{-1}$ & $8.09523809523810\times10^{-1}$ & $1.00\times10^{-15}$ \\
		12 & $8.26086956521738\times10^{-1}$ & $8.26086956521739\times10^{-1}$ & $1.00\times10^{-15}$ \\
		13 & $8.40000000000009\times10^{-1}$ & $8.40000000000000\times10^{-1}$ & $9.00\times10^{-15}$ \\
		14 & $8.51851851851850\times10^{-1}$ & $8.51851851851852\times10^{-1}$ & $2.00\times10^{-15}$ \\
		15 & $8.62068965515871\times10^{-1}$ & $8.62068965517241\times10^{-1}$ & $1.37\times10^{-12}$ \\
		\bottomrule
	\end{tabular}
	\caption{Problems \ref{p1} and \ref{p2}, step ratios $r_{\omega}=f_{\omega}\,/f_{\omega-1}$.}
	\label{tab:prob1a}
\end{table}
The table also demonstrates that the computed ratios fit the formula
\begin{equation}
r_{\omega} = \frac{f_\omega}{f_{\omega-1}} = \frac{2\omega-5}{2\omega-1},
\qquad \omega = 3,4,\ldots
\label{eq:p1ratio}
\end{equation}
Since $r_{\omega}\nearrow1$ (as $1-r_{\omega}=4/(2\omega-1)\approx 2/\omega\to0$),
the convergence is algebraic in the sense of Definition~\ref{def:rate} (i.e. Q-sublinear in the standard sense).

\begin{figure}[h]
\centering
\fbox{\includegraphics[width=0.5\linewidth]{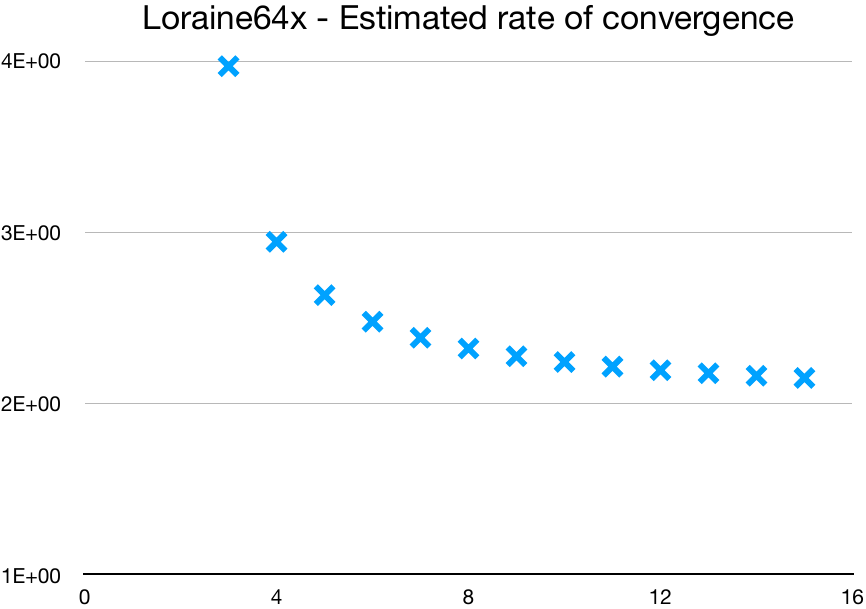}}
\caption{Problem \ref{p2}, asymptotic convergence rate.}
\label{fig:prob2_rate}
\end{figure}

From \eqref{eq:p1ratio} we get the formula for $f_\omega$ as
\[
f_{\omega} = f_{2}\prod_{k=3}^{\omega}r_k
= \tfrac{1}{3}\prod_{k=3}^{\omega}\frac{2k-5}{2k-1}\,,
\]
where the numerators and the denominators, respectively, are $1,3,5,\ldots,(2\omega-5)$ and
$5,7,9,\ldots,(2\omega-1)$. Hence, cancelling common factors, we get
\[
\prod_{k=3}^{\omega}\frac{2k-5}{2k-1}
= \frac{3}{(2\omega-3)(2\omega-1)}
\]
and thus
\begin{equation}
\boxed{f_{\omega} \;=\; -\frac{1}{(2\omega-3)(2\omega-1)}\;,
	\qquad \omega = 2,3,4,\ldots}
\label{eq:p1exact}
\end{equation}
The numbers in Table~\ref{tab:prob1} exactly follow this formula, confirming the analysis.
Figure~\ref{fig:prob2_rate}
shows the convergence rate calculated for every successive iteration, clearly confirming
the asymptotic convergence rate $O(\omega^{-2})$.

\begin{example}[Stengle]\label{p3}
Consider the problem first thoroughly studied in \cite{stengleComplexityEstimatesSchmudgen1996}: 
\[
	\min_{x}\ 1-x^2 \quad \text{s.t.} \quad  (1-x^2)^3\geq 0.
    \tag{P\ref{p3}}
\]
\end{example}

\subsubsection*{Numerical results}
Table~\ref{tab:prob3} shows the values of $f_\omega$ computed by \lora for odd relaxation orders 5,7,\ldots,45. 
\begin{table}[h]
\centering
\begin{tabular}{cc@{\qquad\qquad}cc}
	\toprule
	$\omega$ & $f_{\omega}$ & $\omega$ & $f_{\omega}$ \\
	\midrule
	5  & $-6.66666666666665\times10^{-2}$ & 27 & $-1.48148148148142\times10^{-3}$ \\
	7  & $-2.85714285714285\times10^{-2}$ & 29 & $-1.27713920817352\times10^{-3}$ \\
	9  & $-1.58730158730158\times10^{-2}$ & 31 & $-1.11234705227999\times10^{-3}$ \\
	11 & $-1.01010101010099\times10^{-2}$ & 33 & $-9.77517106549363\times10^{-4}$ \\
	13 & $-6.99300699300696\times10^{-3}$ & 35 & $-8.65800865800866\times10^{-4}$ \\
	15 & $-5.12820512820488\times10^{-3}$ & 37 & $-7.72200772200772\times10^{-4}$ \\
	17 & $-3.92156862745087\times10^{-3}$ & 39 & $-6.93000693000693\times10^{-4}$ \\
	19 & $-3.09597523219807\times10^{-3}$ & 41 & $-6.25390869293308\times10^{-4}$ \\
	21 & $-2.50626566416014\times10^{-3}$ & 43 & $-5.67214974475326\times10^{-4}$ \\
	23 & $-2.07039337474112\times10^{-3}$ & 45 & $-5.16795865633075\times10^{-4}$ \\
	25 & $-1.73913043478253\times10^{-3}$ &    &                        \\
	\bottomrule
\end{tabular}
\caption{Problem \ref{p3}, objective function values computed by \lora.}
\label{tab:prob3}
\end{table}
\subsubsection*{Exact formula}
The numbers in Table~\ref{tab:prob3} exactly follow the formula 
\begin{equation}
\boxed{f_{\omega}=-\frac{1}{\omega(\omega-2)}\;,
	\qquad \omega = 2,3,4,\ldots}
\label{eq:p1exact3}
\end{equation}
(obtained similarly as for the previous problems), confirming the analysis of \cite{henrion2026}. 

Note that the number of correct digits computed by {\tt Loraine.jl} depends only on the stopping criterion of the solver. For example, for selected values of $\omega$, Table~\ref{tab:prob3a} shows the results of {\tt Loraine.jl} with {\tt Float64x8} and with the stopping criterion $\tau_{\rm lor} = 10^{-40}$; the correct digits are in bold.

\begin{table}[h]
\centering
\begin{tabular}{cc}
	\toprule
	$\omega$&
	$f_\omega$\\
	\midrule
	35 & {\bf -8.658008658008658008658008658008657}857996254197999$\times10^{-4}$\\
	37 & {\bf -7.722007722007722007722007722007721}966624038301933$\times10^{-4}$\\
	39 & {\bf -6.93000693000693000693000693000692}7320556537075827$\times10^{-4}$\\
	\bottomrule
\end{tabular} 
\caption{Problem \ref{p3}, objective function values for $\tau_{\rm lor} = 10^{-40}$ computed by {\tt Loraine.jl} with {\tt Float64x8}.}
\label{tab:prob3a}
\end{table}

\begin{figure}[h]
\centering
\fbox{\includegraphics[width=0.5\linewidth]{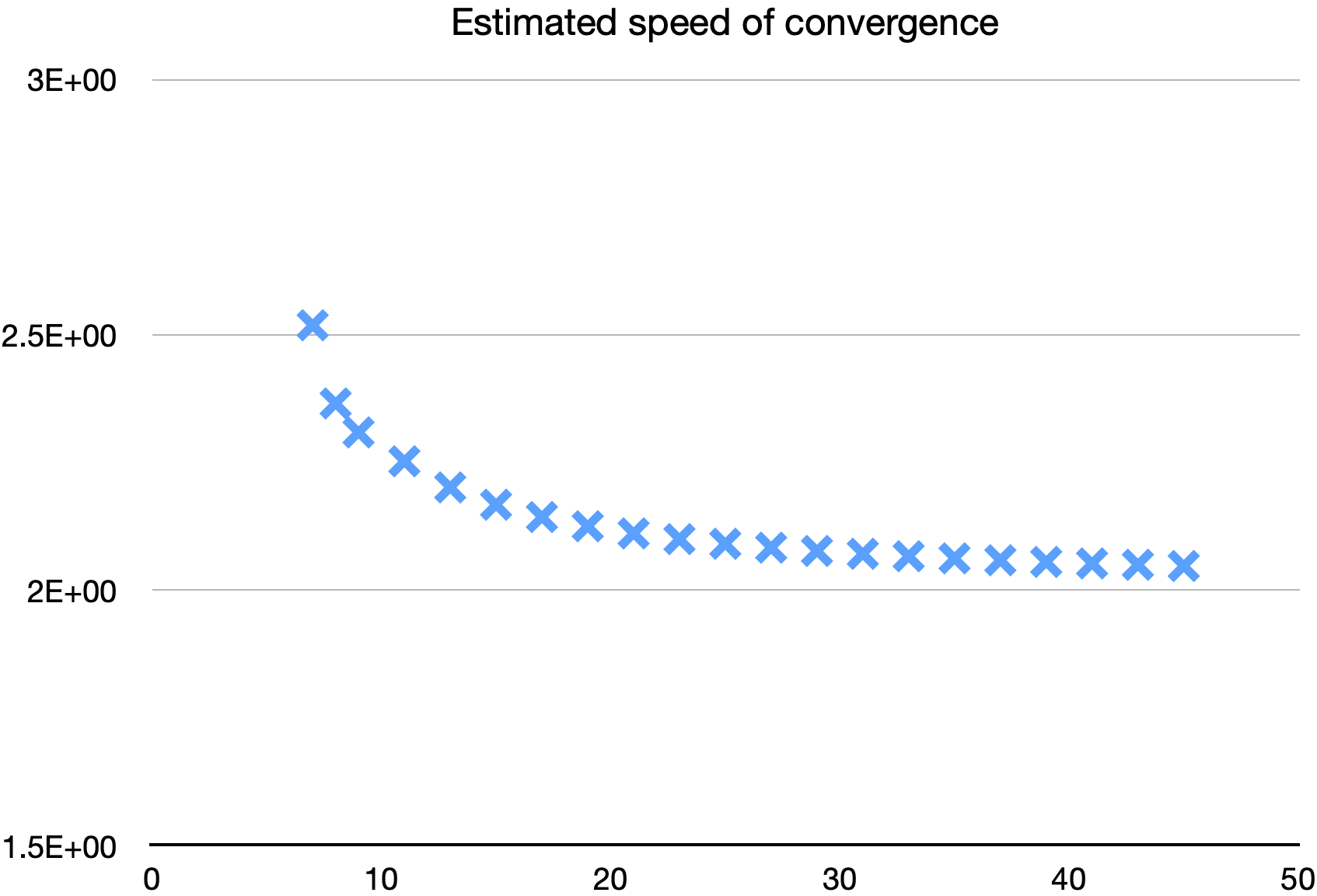}}
\caption{Problem \ref{p3}, asymptotic convergence rate.}
\label{fig:ex2r}
\end{figure}

Figure~\ref{fig:ex2r}
shows the convergence rate calculated for every successive iteration, clearly confirming
the asymptotic convergence rate $O(\omega^{-2})$.

\subsection{Transverse intersection}
\label{sec:ti}
The problems in this group do satisfy LICQ but do not satisfy the strict complementarity condition (SC), another sufficient condition of finite convergence. We prove this fact in the next lemma. The idea for studying such problems comes from \cite{baldiDegreeBoundsPutinars2024}, where both upper and lower bounds for a problem of this kind are computed. Our numerical analysis suggests convergence rates which are compatible with the theoretical ones in \cite{baldiDegreeBoundsPutinars2024}.
\begin{lemma}
	Consider the optimization problem
	$$
	\min_{\xi\in\mathbb{R}^n} g_1(\xi) g_2(\xi)\quad \text{\rm s.t.} \quad g_1(\xi)\ge 0,\ g_2(\xi)\ge 0
	$$
	with $g_1,g_2$ polynomials in $\mathbb{R}[{\vb x}]$ having at least one common root $\tilde{\xi}$. Assume that $\nabla g_1(\tilde{\xi})$ and $\nabla g_2(\tilde{\xi})$ are linearly independent. Then
	\begin{itemize}
		\item[(i)] There is a minimizer $\xi^*$ at which both constraints are active and satisfy LICQ.
		\item[(ii)] Strict complementarity is violated at $\xi^*$.
	\end{itemize}
\end{lemma}
\begin{proof}
	(i)\ The point $\xi^*$ is obviously equal to the root $\tilde{\xi}$ and is also a global minimizer of the problem.\\
	(ii)\ With both constraints active, the first order optimality condition reduces to the system
	$$
	\lambda \nabla g_1(\xi) + \mu \nabla g_2(\xi) = 0
	$$
	with nonnegative multipliers $\lambda,\mu\in\mathbb{R}$. Then, due to assumed linear independence, $\lambda=\mu=0$, hence strict complementarity does not hold.
\end{proof}
\begin{example}\label{p4}
Consider the problem
	\[
	\min_{x,y}\ xy \quad \text{s.t.} \quad x\ge 0,\ y\ge 0,\  1-x^2-y^2\geq 0.
    \tag{P\ref{p4}}
	\]
\end{example}
\subsubsection*{Numerical results and approximate formula}
Table~\ref{tab:prob4} shows the results for the increasing moment relaxation order.
For this problem, we did not find a closed formula, but only an approximate one. Nevertheless, the approximate formula confirms the suspected convergence rate $r=4$.
The third column of Table~\ref{tab:prob4} shows the values of the approximate formula 
$$
\boxed{\tilde{f}_{\omega}=-\frac{(7\omega-9)(\omega-1)}{20\,\bigl((2\omega-3)(2\omega-1)\bigr)^{3}}}
$$ 
followed by the relative error
$$
\frac{|f_{\omega}-\tilde{f}_{\omega}|}{|f_{\omega}|}.
$$
\begin{table}[h]
	\centering
\begin{tabular}{cccc}
	\toprule
	$\omega$ & $f_\omega$ & $\tilde{f}_{\omega}$ & relative error \\
	\midrule
	3  & $-3.40816111612\times10^{-4}$ & $-3.55555555555556\times10^{-4}$ & $4.32474975256\times10^{-2}$ \\
	5  & $-2.06268248370\times10^{-5}$ & $-2.07960903350170\times10^{-5}$ & $8.20608597418\times10^{-3}$ \\
	7  & $-4.10372976622\times10^{-6}$ & $-4.10367665490165\times10^{-6}$ & $1.29422075199\times10^{-5}$ \\
	9  & $-1.30450886320\times10^{-6}$ & $-1.30266639527783\times10^{-6}$ & $1.41238436630\times10^{-3}$ \\
	11 & $-5.36007749941\times10^{-7}$ & $-5.35254380195185\times10^{-7}$ & $1.40552024834\times10^{-3}$ \\
	13 & $-2.59070669905\times10^{-7}$ & $-2.58798389085231\times10^{-7}$ & $1.05099052841\times10^{-3}$ \\
	15 & $-1.40073609500\times10^{-7}$ & $-1.39985801065216\times10^{-7}$ & $6.26873504707\times10^{-4}$ \\
	17 & $-8.22146755\times10^{-8}$ & $-8.21969628900337\times10^{-8}$ & $2.15443409082\times10^{-4}$ \\
	\bottomrule
\end{tabular}
	\caption{Problem 4, objective function values computed by \lora, values of approximate formula and relative error of the formula.}
	\label{tab:prob4}
\end{table}

\begin{figure}[h]
	\centering
	\fbox{\includegraphics[width=0.5\linewidth]{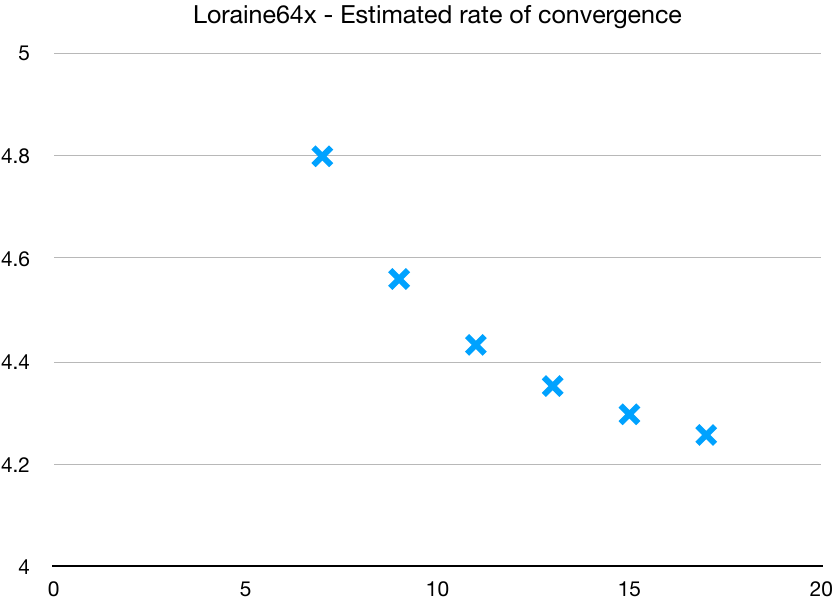}}
	\caption{Problem 4, asymptotic convergence rate.}
	\label{fig:prob4r}
\end{figure}

Figure~\ref{fig:prob4r}
shows the convergence rate calculated for every successive iteration, confirming
asymptotic convergence rate $O(\omega^{-4})$.
\begin{example}\label{p5}
Consider the problem
	\[
	\min_{x,y}\ (1-x)(1-y) \quad \text{s.t.} \quad 1-x\ge 0,\ 1+x\ge 0,\ 1-y\ge 0,\  1+y\geq 0.
    \tag{P\ref{p5}}
	\]
\end{example}
\subsubsection*{Numerical results}
The sequence of objective values was calculated for $\omega=3,\dots,16$ and is presented in Table~\ref{tab:prob5}.
\begin{table}[h]
	\centering
	\begin{tabular}{rc@{\qquad\qquad}rc}
		\toprule
		$\omega$ & $f_{\omega}$ & $\omega$ & $f_{\omega}$ \\
		\midrule
		3  & $-1.922\,281\,042\times10^{-3}$ &  4 & $-3.704\,856\,685\times10^{-4}$ \\
		5  & $-1.162\,356\,945\times10^{-4}$ &  6 & $-4.742\,507\,671\times10^{-5}$ \\
		7  & $-2.282\,269\,965\times10^{-5}$ &  8 & $-1.230\,349\,349\times10^{-5}$ \\
		9  & $-7.206\,147\,412\times10^{-6}$ & 10 & $-4.496\,225\,786\times10^{-6}$ \\
		11 & $-2.948\,784\,466\times10^{-6}$ & 12 & $-2.013\,458\,887\times10^{-6}$ \\
		15 & $-7.669\,471\,734\times10^{-7}$ & 14 & $-1.031\,727\,436\times10^{-6}$ \\
		   &                                 & 16 & $-5.819\,203\,144\times10^{-7}$ \\
		\bottomrule
	\end{tabular}
	\caption{Problem 5, objective function values computed by \lora.}
	\label{tab:prob5}
\end{table}

\subsubsection*{Exact formula}
Based on the values of $f_\omega$ in Table~\ref{tab:prob5}, the conjectured exact formula is
\begin{equation}
\boxed{\,f_{\omega} \;=\; -\frac{\beta^4}{(\omega-1)^2\bigl[(\omega-1)^2-\beta^2\bigr]},
	\qquad \beta=\sqrt{2}-1.}
\label{eq:ds4exact}
\end{equation}
Every computed value matches this formula to all available digits.
\begin{example}\label{p6}
Consider the problem
	\[
	\min_{x,y}\ (1-x^2)(1-y^2) \quad \text{s.t.} \quad 1-x^2\ge 0,\ 1-y^2\ge 0.
    \tag{P\ref{p6}}
	\]
\end{example}
\subsubsection*{Numerical results}

The sequence of objective values is computed for $\omega=3,\dots,21$ and presented in Table~\ref{tab:prob6}.

\begin{table}[h]
	\centering
\begin{tabular}{r@{\qquad}c@{\qquad\qquad}r@{\qquad}c}
	\toprule
	$\omega$ & $f_{\omega}$ & $\omega$ & $f_{\omega}$ \\
	\midrule
	3  & $-8.883\,476\,483\!\times\!10^{-3}$ & 13 & $-5.705\,674\,912\!\times\!10^{-6}$ \\
	4  & $-1.566\,399\,741\!\times\!10^{-3}$ & 14 & $-3.927\,607\,484\!\times\!10^{-6}$ \\
	5  & $-4.805\,702\,604\!\times\!10^{-4}$ & 15 & $-3.075\,873\,372\!\times\!10^{-6}$ \\
	6  & $-1.724\,493\,922\!\times\!10^{-4}$ & 16 & $-2.229\,110\,721\!\times\!10^{-6}$ \\
	7  & $-9.262\,141\,712\!\times\!10^{-5}$ & 17 & $-1.801\,536\,853\!\times\!10^{-6}$ \\
	8  & $-4.511\,632\,750\!\times\!10^{-5}$ & 18 & $-1.357\,465\,924\!\times\!10^{-6}$ \\
	9  & $-2.905\,892\,363\!\times\!10^{-5}$ & 19 & $-1.124\,056\,447\!\times\!10^{-6}$ \\
	10 & $-1.677\,798\,404\!\times\!10^{-5}$ & 20 & $-8.732\,487\,003\!\times\!10^{-7}$ \\
	11 & $-1.185\,626\,918\!\times\!10^{-5}$ & 21 & $-7.371\,961\,166\!\times\!10^{-7}$ \\
	12 & $-7.601\,419\,726\!\times\!10^{-6}$ &    & \\
	\bottomrule
\end{tabular}
    	\caption{Problem 6, objective function values computed by \lora.}
	\label{tab:prob6}
\end{table}

\subsubsection*{Exact formula}
Using the computed values of $f_\omega$, we conjecture the exact formula as
\begin{equation}
\boxed{\,f_{\omega} \;=\; -\frac{\alpha^4/4}{(\omega-c)^2\bigl[(\omega-c)^2-\alpha^2\bigr]},
	\qquad
	c=\begin{cases}1, & \omega\ \text{odd},\\[2pt]
		   \alpha, & \omega\ \text{even}.\end{cases}}
\label{eq:ds1exact}
\end{equation}
with $\alpha=2(\sqrt2-1)$.

For every odd $\omega$ and every even $\omega\ge 8$ the formula matches the computed data to all available digits. Both subsequences, for odd $\omega$ and even $\omega$, decay as $\omega^{-4}$.

\begin{example}\label{p7}
Let
	$g_1 = 1-(1/2-x)^2-y^2$ and $g_2 = 1-(1/2+x)^2-y^2$. Consider the problem
	\[
	\min_{x,y}\ g_1 g_2 \quad \text{s.t.} \quad g_1\ge 0,\ g_2\ge 0.
    \tag{P\ref{p7}}
	\]
\end{example}
\begin{example}\label{p8}
	This is the same as the previous problem but in three variables. Let
	$g_1 = 1-(1/2-x)^2-y^2-z^2$ and $g_2 = 1-(1/2+x)^2-y^2-z^2$; consider the problem
	\[
	\min_{x,y,z}\ g_1 g_2 \quad \text{s.t.} \quad g_1\ge 0,\ g_2\ge 0.
    \tag{P\ref{p8}}
	\]
\end{example}

\subsubsection*{Numerical results and approximate formula}
Table~\ref{tab:prob7} shows the results for increasing moment relaxation order. 
We only show results for Problem~\ref{p7} as the results for Problem~\ref{p8} are identical.
As in Problem~\ref{p4}, for Problems~\ref{p7} and \ref{p8} we did not manage to find a closed formula, but only an approximate one. Also in these cases the approximate formulas confirm the suspected convergence rate $r=4$. 

The third column of Table~\ref{tab:prob7} shows the values of the approximate formula 
$$
\boxed{\tilde{f}_{\omega}=-\frac{1}{30\omega^4},}
$$ 
followed by the relative error
$$
\frac{|f_{\omega}-\tilde{f}_{\omega}|}{|f_{\omega|}}.
$$
The relative error remains stable with growing $\omega$, again strongly suggesting convergence rate $r=4$.

\begin{table}[h]
    \centering
\begin{tabular}{cccc}
    \toprule
    $\omega$ & $f_\omega$ & $\tilde{f}_{\omega}$ & relative error \\
    \midrule
    3  & $-3.52149796\times10^{-3}$ & $-4.1152263374\times10^{-4}$ & $8.8313989148\times10^{-1}$ \\
    4  & $-4.15907841\times10^{-4}$ & $-1.3020833333\times10^{-4}$ & $6.8692984239\times10^{-1}$ \\
    5  & $-8.76569362\times10^{-5}$ & $-5.3333333333\times10^{-5}$ & $3.9156744868\times10^{-1}$ \\
    6  & $-3.32229009\times10^{-5}$ & $-2.5720164609\times10^{-5}$ & $2.2583025828\times10^{-1}$ \\
    7  & $-1.64384851\times10^{-5}$ & $-1.3883104262\times10^{-5}$ & $1.5545111501\times10^{-1}$ \\
    8  & $-8.57410324\times10^{-6}$ & $-8.1380208333\times10^{-6}$ & $5.0860410058\times10^{-2}$ \\
    9  & $-5.33248486\times10^{-6}$ & $-5.0805263425\times10^{-6}$ & $4.7249738928\times10^{-2}$ \\
    10 & $-3.44128467\times10^{-6}$ & $-3.3333333333\times10^{-6}$ & $3.1369487566\times10^{-2}$ \\
    11 & $-2.23398436\times10^{-6}$ & $-2.2767115179\times10^{-6}$ & $1.9125987920\times10^{-2}$ \\
    12 & $-1.59936766\times10^{-6}$ & $-1.6075102881\times10^{-6}$ & $5.0911546291\times10^{-3}$ \\
    13 & $-1.16978680\times10^{-6}$ & $-1.1670926555\times10^{-6}$ & $2.3031072962\times10^{-3}$ \\
    14 & $-8.54458004\times10^{-7}$ & $-8.6769401638\times10^{-7}$ & $1.5490535895\times10^{-2}$ \\
    15 & $-6.48431772\times10^{-7}$ & $-6.5843621399\times10^{-7}$ & $1.5428673337\times10^{-2}$ \\
    16 & $-5.08461470\times10^{-7}$ & $-5.0862630208\times10^{-7}$ & $3.2417811980\times10^{-4}$ \\
    17 & $-4.00180264\times10^{-7}$ & $-3.9910122404\times10^{-7}$ & $2.6963847386\times10^{-3}$ \\
    18 & $-3.15280581\times10^{-7}$ & $-3.1753289641\times10^{-7}$ & $7.1438443843\times10^{-3}$ \\
    19 & $-2.57433707\times10^{-7}$ & $-2.5577867982\times10^{-7}$ & $6.4289451267\times10^{-3}$ \\
    20 & $-2.11947574\times10^{-7}$ & $-2.0833333333\times10^{-7}$ & $1.7052521991\times10^{-2}$ \\
    \bottomrule
\end{tabular}
    \caption{Problem \ref{p7}: computed objective values, asymptotic approximations $1/(30\omega^4)$, and relative errors.}
    \label{tab:prob7}
\end{table}

\begin{figure}[h]
\centering
\fbox{\includegraphics[width=0.5\linewidth]{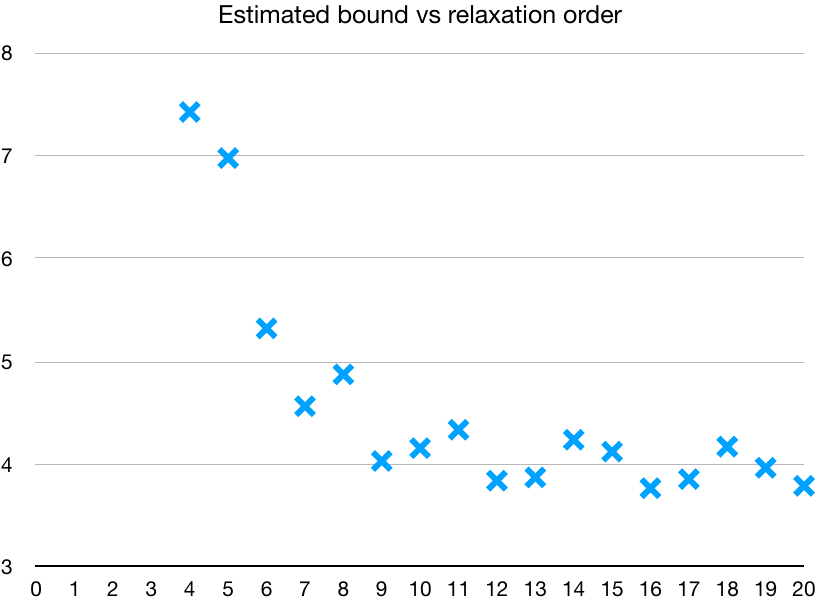}}
\caption{Problem \ref{p7}, asymptotic convergence rate.}
\label{fig:prob7_rate}
\end{figure}

Figure~\ref{fig:prob7_rate}
shows the convergence rate calculated for every successive iteration, clearly confirming
asymptotic convergence rate $O(\omega^{-4})$.

\subsection{Summary of closed and approximate formulas for Problems \ref{p1}--\ref{p8}}
\label{sec:algebraic_conv_table}
These demonstrate algebraic convergence of the moment-SOS hierarchy. For some of them, we have found a strong indication of a closed formula, for others just an approximate formula. These are summarized in Table~\ref{tab:formulas}.
\begin{table}[h]
\begin{center}
	\begin{tabular}{c@{\qquad}l>{$\displaystyle}c<{$}>{$\displaystyle}c<{$}}
		\toprule
		problem & formula type & \multicolumn{1}{c}{formula for $|f_\omega|$} & \multicolumn{1}{c}{rate}\\
		\midrule\\[-0.5em]
		1,2 & closed & \frac{1}{(2\omega-3)(2\omega-1)} & \frac{1}{\omega^2}\\[1.5em]
		3 & closed & \frac{1}{\omega(\omega-2)} & \frac{1}{\omega^2}\\[1.5em]
		4 & approximate & \frac{(7\omega-9)(\omega-1)}{20\,\bigl((2\omega-3)(2\omega-1)\bigr)^{3}} & \frac{1}{\omega^4}\\[1.75em]
		5 & closed & \frac{\beta^4}{(\omega-1)^2\bigl[(\omega-1)^2-\beta^2\bigr]},\quad
		\beta = \sqrt{2}-1 & \frac{1}{\omega^4}\\[1.5em]
		6 & closed & \frac{\alpha^4/4}{(\omega-c)^2\bigl[(\omega-c)^2-\alpha^2\bigr]},
		\quad
		c=\begin{cases}1, & \omega\ \text{odd},\\[2pt]
			\alpha, & \omega\ \text{even}.\end{cases}\;,\quad
		\alpha = 2(\sqrt{2}-1) & \frac{1}{\omega^4}\\[1.5em]
		7,8 & approximate & \frac{1}{30\omega^4} & \frac{1}{\omega^4}\\[1em]
		\bottomrule
	\end{tabular}
\end{center}
    \caption{Conjectured formulas for Problems \ref{p1}--\ref{p8} exhibiting algebraic convergence.}
\label{tab:formulas}
\end{table}

\section{Geometric convergence}
\label{sec:geometric_conv}

\begin{example}\label{p9}
This problem is a slight variation of \cite[Ex.~A6]{baldiExactMomentRepresentation2024}. Consider
    \[
    \min_{x,y} \ -x-y\quad\text{s.t.}\quad
		1-x^2-y^2\geq 0,\ -xy\geq 0,\ x-y\geq 0,\ y-x^2\geq 0.
        \tag{P\ref{p9}}
    \]
\end{example}

\subsubsection*{Numerical results}
The minimum is $f_{\min}=0$, since the feasible set consists of the origin only. Table~\ref{tab:p12data} shows the computed objective value $f_{\omega}$, the step ratio
$r_{\omega}=f_{\omega}/f_{\omega-1}$, and its successive differences
$\Delta r_{\omega}=r_{\omega}-r_{\omega-1}$.

\begin{table}[h]
	\centering\renewcommand{\arraystretch}{1.15}
\begin{tabular}{ccccc}
	\toprule
	$\omega$ & $f_{\omega}$ & $r_{\omega}$ & $\Delta r_{\omega}$ & $c\,\eta^{-\omega}$ \\
	\midrule
	2 & $-1.2213\times10^{-3}$  & ---                   & ---                  & $1.3270\times10^{-3}$  \\
	3 & $-3.3036\times10^{-6}$  & $2.7050\times10^{-3}$ & ---                  & $4.8339\times10^{-6}$  \\
	4 & $-1.0638\times10^{-8}$  & $3.2201\times10^{-3}$ & $5.151\times10^{-4}$ & $1.7609\times10^{-8}$  \\
	5 & $-3.6283\times10^{-11}$ & $3.4107\times10^{-3}$ & $1.906\times10^{-4}$ & $6.4144\times10^{-11}$ \\
	6 & $-1.2704\times10^{-13}$ & $3.5014\times10^{-3}$ & $9.066\times10^{-5}$ & $2.3366\times10^{-13}$ \\
	7 & $-4.5103\times10^{-16}$ & $3.5503\times10^{-3}$ & $4.892\times10^{-5}$ & $8.5118\times10^{-16}$ \\
	8 & $-1.6143\times10^{-18}$ & $3.5790\times10^{-3}$ & $2.875\times10^{-5}$ & $3.1006\times10^{-18}$ \\
	9 & $-5.8065\times10^{-21}$ & $3.5970\times10^{-3}$ & $1.798\times10^{-5}$ & $1.1295\times10^{-20}$ \\
	\bottomrule
\end{tabular}
	\caption{Problem~\ref{p9}: objective values, step ratios and their differences,
		computed by \lora. The last column is the geometric upper bound
		$c\,\eta^{-\omega}$ from \eqref{eq:rate_geo} with $\eta=1/r_\infty$ and $c=100$.}
	\label{tab:p12data}
\end{table}

\subsubsection*{Estimated asymptotic convergence factor}

The ratios in Table~\ref{tab:p12data} suggest convergence {of $r_\omega$} to a
limit $r_\infty\in(0,1)$. If $r_{\omega}\to r_\infty$, then
\[
\lim_{\omega\to\infty}\bigl(|f_{\omega}|\bigr)^{1/\omega}
=r_\infty.
\]
This would establish geometric convergence in the sense of
Definition~\ref{def:rate}, with any parameter
$\eta<1/{r_\infty}$ sufficiently close to
$1/{r_\infty}$.

Based on the numerical results, we propose the following formula for $r_\infty$:
\begin{equation}\label{eq:rinf}
\boxed{r_\infty=\frac{3+2\sqrt{2}}{1600}
\approx3.64277\times10^{-3}.}
\end{equation}

Setting $\eta=1/{r_\infty}=(40(\sqrt{2}-1))^2\approx 274.5$, 
each relaxation step reduces the gap by the factor $\eta\approx274.5$, gaining about $2.44$ correct decimal digits per step.

The last column of Table~\ref{tab:p12data} shows the upper bound 
\[f_{\min}-f_\omega\leq c\, \eta^{-\omega}\] 
with $c=100$ and the conjectured $\eta$.

\section{Arbitrarily large finite convergence}
\label{sec:large_finite}
In this section we consider several families of polynomial optimization problems with objective functions $f^{(\epsilon)}$ parameterized by $\epsilon>0$, with $\epsilon$ taking the values $1,1/2,1/4,\ldots$. The purpose is to demonstrate that finite convergence may occur at arbitrarily high relaxation orders when $\beta_{\rm BHC}$ tends to zero as $\epsilon\to0$. Equivalently, our high-precision numerical computations show that \[\lim_{\epsilon \to 0^+}\sosdeg(f^{(\epsilon)} - f^{(\epsilon)}_{\min}) = +\infty\]
and we provide conjectures for the asymptotic order.

We begin with two classic nonnegative polynomials that are not sums of squares, and then consider problems illustrating the roles of slackness, strict complementarity, and the linear independence constraint qualification in Conjecture~\ref{conj:qualitative}. For each problem, we indicate in parentheses which part of the BHC is violated; the violation will be analyzed in Section~\ref{sec:BHC_conditioning}. 

\begin{example}[SOSC]\label{p10}
Let
\[
M(x,y)=x^4y^2+x^2y^4+1-3x^2y^2
\]
be the Motzkin polynomial, and define
\[
M^{(\epsilon)}(x,y)=M(x/\epsilon,y/\epsilon).
\]
We consider the following three problems, which differ only slightly in their feasible sets:
\[
\min_{x,y}\ M^{(\epsilon)}
\quad\text{s.t.}\quad 1-x^2-y^2\geq0
\tag{P\ref{p10}(a)}
\]
\[
\min_{x,y}\ M^{(\epsilon)}
\quad\text{s.t.}\quad
1-x^2\geq0,\quad 1-y^2\geq0
\tag{P\ref{p10}(b)}
\]
\[
\min_{x,y}\ M^{(\epsilon)}
\quad\text{s.t.}\quad
1-x^2\geq0,\quad 1-y^2\geq0,\quad
(1-x^2)(1-y^2)\geq0.
\tag{P\ref{p10}(c)}
\]
\end{example}

\begin{example}[SOSC]\label{p11}
We repeat the experiment in Example~\ref{p10} with the Robinson polynomial
\[
R(x,y)=x^6+y^6+1
-(x^4y^2+x^4+x^2y^4+y^4+x^2+y^2)
+3x^2y^2,
\]
and define $R^{(\epsilon)}(x,y)=R(x/\epsilon,y/\epsilon)$. The three problems are
\[
\min_{x,y}\ R^{(\epsilon)}
\quad\text{s.t.}\quad 1-x^2-y^2\geq0
\tag{P\ref{p11}(a)}
\]
\[
\min_{x,y}\ R^{(\epsilon)}
\quad\text{s.t.}\quad
1-x^2\geq0,\quad 1-y^2\geq0
\tag{P\ref{p11}(b)}
\]
\[
\min_{x,y}\ R^{(\epsilon)}
\quad\text{s.t.}\quad
1-x^2\geq0,\quad 1-y^2\geq0,\quad
(1-x^2)(1-y^2)\geq0.
\tag{P\ref{p11}(c)}
\]
\end{example}

\begin{example}[SOSC$+$slack]
\label{p12}
This problem is taken from \cite[Ex.~3.7]{netzerExposedFacesSemidefinitely2010a}. Let
\[
g_1=y-x^3,\quad g_2=x+1,\quad
g_3=y,\quad g_4=1-y,
\]
and define
\[
f^{(\epsilon)}=y-3\epsilon^2x+2\epsilon^3.
\]
We consider the problem
\[
\min_{x,y}\ f^{(\epsilon)}
\quad\text{s.t.}\quad
g_1\geq0,\quad g_2\geq0,\quad
g_3\geq0,\quad g_4\geq0.
\tag{P\ref{p12}}
\]
\end{example}

\begin{example}[SC]\label{p13}
Let
\[
g_1=x,\quad g_2=y,\quad
g_3=1-x^2-y^2,
\]
and define
\[
f^{(\epsilon)}=xy+x^3+y^3+\epsilon(x+y).
\]
We consider the problem
\[
\min_{x,y}\ f^{(\epsilon)}
\quad\text{s.t.}\quad
g_1\geq0,\quad g_2\geq0,\quad g_3\geq0.
\tag{P\ref{p13}}
\]
\end{example}

\begin{example}[LICQ]\label{p14}
Let
\[
g_1^{(\epsilon)}=-x^3-y-3\epsilon^2x,\quad
g_2=y,\quad g_3=1-x^2-y^2,
\]
and define $f=-x$. We consider the problem
\[
\min_{x,y}\ f
\quad\text{s.t.}\quad
g_1^{(\epsilon)}\geq0,\quad g_2\geq0,\quad g_3\geq0.
\tag{P\ref{p14}}
\]
\end{example}

\subsection{Numerical results and conjectured formulas}
\label{sec:numerical_results}
In these problems, the goal of the experiments was to find the order of finite convergence, i.e. the smallest relaxation order $\omega$ for which the order $\omega$ relaxation is equal to the minimum. We know that, by construction, for all the problems the minimum is zero. Therefore, we consider the relaxation with an objective value below $10^{-14}$ exact. The typical results are shown for Problem~\ref{p11}(a) in Table~\ref{tab:prob91}. It displays the computed objective values for decreasing parameter $\epsilon$ (i.e., increasing parameter $k$, where
$\epsilon = 2^{1-k}$), against increasing values of the relaxation order $\omega$. Not all combinations of $k$ and $\omega$ are presented, as the ``jump'' of the objective value towards zero is quite apparent.
\begin{table}[h]
    \centering
    \small
    \setlength{\tabcolsep}{2pt}
    \renewcommand{\arraystretch}{0.9}
    \begin{tabular}{r|cccccccccc}
        \toprule
         \multicolumn{10}{c}{relaxation order $\omega$} \\
        \cmidrule(l){2-10}
        $k$  & 3 & 4 & 5 & 6 & 7 & 10 & 11 & 18 & 19 \\
        \midrule
        2 & $1.2\!\times\!10^{-1}$ & $\mathbf{1.6\!\times\!10^{-16}}$ & & & & & & & \\
        3 & $3.6\!\times\!10^{-1}$ & $3.6\!\times\!10^{-2}$ & $\mathbf{1.9\!\times\!10^{-16}}$ & & & & & & \\
        4 & $5.7\!\times\!10^{-1}$ & $2.3\!\times\!10^{-1}$ & $7.4\!\times\!10^{-2}$ & $8.6\!\times\!10^{-3}$ & $\mathbf{1.5\!\times\!10^{-15}}$ & & & & \\
        5 & & & & & & $2.1\!\times\!10^{-3}$ & $\mathbf{3.9\!\times\!10^{-15}}$ & & \\
        6 & & & & & & & & $5.0\!\times\!10^{-4}$ & $\mathbf{1.1\!\times\!10^{-16}}$ \\
        \bottomrule
    \end{tabular}
    \caption{Optimal objective values for various parameters $k$ and $\omega$ for Problem \ref{p11}(a).}
    \label{tab:prob91}
\end{table}

The next Table~\ref{tab:prob911} shows the smallest relaxation orders of finite convergence (i.e., the orders giving optimal values below $10^{-14}$) for all problems from this group. 
These are the bold numbers in the left column for every problem. Based on these numbers, we propose a general formula for every problem, as shown in Table~\ref{tab:arb}. Numbers computed by these formulas are in the right column of Table~\ref{tab:prob911} for every problem. We are not expecting exact fit for every formula. However, the formulas track the correct growth throughout, differing from the computed orders by at most one order once $k$ is moderately large.
More data would help to confirm or strengthen the formulas, but this is infeasible: for instance, for Problem~\ref{p10}(a) with $k=7$, the expected order of finite convergence is 35, leading to an SDP problem of prohibitive size (needing very long CPU time) for the high-precision solver.
\begin{table}[h]
	\centering
	\begin{tabular}{r|cc|cc|cc|cc|cc|cc|cc|cc|cc}
		\toprule
		\multicolumn{19}{c}{Finite convergence order $\omega$ for problems} \\
		\cmidrule(l){2-19}
		{$k$}  & \multicolumn{2}{c}{\ref{p10}(a)} & \multicolumn{2}{c}{\ref{p10}(b)} & \multicolumn{2}{c}{\ref{p10}(c)} & \multicolumn{2}{c}{\ref{p11}(a)} & \multicolumn{2}{c}{\ref{p11}(b)} & \multicolumn{2}{c}{\ref{p11}(c)} & \multicolumn{2}{c}{\ref{p12}} & \multicolumn{2}{c}{\ref{p13}} & \multicolumn{2}{c}{\ref{p14}}\\
		\midrule
		2  & \textbf{3} &  4&  \textbf{3} & 4 &\textbf{3} & 4 &  \textbf{4} & 4 & \textbf{4} &  4&  \textbf{4} & 4 & \textbf{2}& -- &\textbf{3} &2&\textbf{3} &3  \\
		3  & \textbf{4} &  5&  \textbf{4} & 5 &\textbf{4} & 5 &  \textbf{5} & 5 & \textbf{6} &  6&  \textbf{5} & 5 & \textbf{3}& 4 &\textbf{3} &2.8&\textbf{3} &3.4  \\
		4  & \textbf{6} &  7&  \textbf{6} & 7 &\textbf{6} & 7 &  \textbf{7} & 7 & \textbf{8} &  8&  \textbf{7} & 7 & \textbf{4}& 4 &\textbf{4} &4&\textbf{4} &4  \\
		5  &\textbf{10} & 11& \textbf{11} &11 &\textbf{10}&11 & \textbf{11} &11 & \textbf{13}& 13& \textbf{11} &11 & \textbf{5}& 5 &\textbf{6} &5.7&\textbf{4} &4.8   \\
		6  &\textbf{18} & 19& \textbf{20} &19 &\textbf{18}&19 & \textbf{19} &19 & \textbf{22}& 22& \textbf{19} &19 & \textbf{8}& 8 &\textbf{8} &8&\textbf{6} &6   \\
		7  &  --  &  --   &  --   &  --     &  --    &  --   &  --   &  --    &  --    &  --   &  --  &  --   & \textbf{15}  &    15 &\textbf{11}&  11.3&\textbf{7} &7.7 \\
        8  &  --  &  --   &  --   &  --     &  --    &  --   &  --   &  --    &  --    &  --   &  --  &  --   &  --  &    -- & \textbf{15} &16&\textbf{9} &10 \\
        9  &  --  &  --   &  --   &  --     &  --    &  --   &  --   &  --    &  --    &  --   &  --  &  --   &  --  &    -- & -- &--&\textbf{13} &13.3 \\
		\bottomrule
	\end{tabular}
	\caption{Finite convergence order for Problems \ref{p10}--\ref{p14}, as computed by \lora (left column in bold) and computed by the respective formula (right column for each problem). For Problem \ref{p13}, the value of $k$ is replaced by $k+7$.} 
	\label{tab:prob911}
\end{table}

\begin{table}[h]
	\centering
	\setlength{\tabcolsep}{4pt}
	\begin{tabular}{@{}l*{4}{>{$\displaystyle}c<{$}}@{}}
		\toprule
		problem & \text{formula }(k) & \text{formula }(\epsilon) & \kappa_\mathrm{BHC} & \|f^{(\epsilon)}\|_1\\
		\midrule\addlinespace[0.5em]
		\ref{p10}(a)--(c) & 2^{k-2}+3 & \frac{1}{2\epsilon}+3 & \frac{2+3\epsilon^2+\epsilon^6}{4\epsilon^4} & 2\epsilon^{-6} + 3\epsilon^{-4} + 1\\[1em]
		\ref{p11}(a,c) & 2^{k-2}+3 & \frac{1}{2\epsilon}+3 &
		\frac{4+5\epsilon^2+2\epsilon^4+\epsilon^6}{2\epsilon^4} & 4\epsilon^{-6} + 5\epsilon^{-4} + 2\epsilon^{-2} + 1\\[1em]
		\ref{p11}(b) & 2^{k-2}+3+F(k-2) & & \frac{4+5\epsilon^2+2\epsilon^4+\epsilon^6}{2\epsilon^4} & 4\epsilon^{-6} + 5\epsilon^{-4} + 2\epsilon^{-2} + 1\\[.5em]
		\ref{p12} & 2^{k-3}-k+6 & \frac{1}{4\epsilon}+\log_2\epsilon+5 & \frac{1}{\epsilon^{3}} & 1 + 3\epsilon^{2} + 2\epsilon^{3}\\[1em]
		\ref{p13} & 2^\frac{k-7}{2} & \frac{1}{8\sqrt{\epsilon}} & \frac{3+2\epsilon}{\epsilon} & 3 + 2\epsilon\\[1em]
		\ref{p14} & 2^\frac{k-2}{2}+2 & \frac{1}{\sqrt{2\epsilon}}+2 & \frac{\sqrt2}{3\epsilon^{2}} & 1\\[.5em]
		\bottomrule
		\end{tabular}
	\caption{Conjectured dependence of the order of finite convergence on a parameter $k$, where $\epsilon$ used in the definition of Problems~\ref{p10}--\ref{p14} is computed as
$\epsilon = 2^{1-k}$ (i.e., $k = 1 - \log_2\epsilon$), for $k=2,3,\ldots$ $F(k)$ stands for the $k$-th Fibonacci number. The last column contains the $\ell_1$ norm of the objective function.}
	\label{tab:arb}
\end{table}

\subsection{BHC conditioning}
\label{sec:BHC_conditioning}
In each of the problems in this section, the BHC hold for small $\epsilon>0$ but fail for
$\epsilon=0$. For each problem, we derive $\kappa_{\mathrm{BHC}}$ as an explicit function of $\epsilon$ and identify which of $\beta_{\mathrm{LICQ}}$, $\beta_{\mathrm{SC}}$, $\beta_{\mathrm{SOSC}}$ and $\beta_{\mathrm{slack}}$ causes its growth as $\epsilon\to0$.

\subsection*{Problem~\ref{p10}} 
\begin{figure}[h]
\centering
\includegraphics[width=0.75\linewidth]{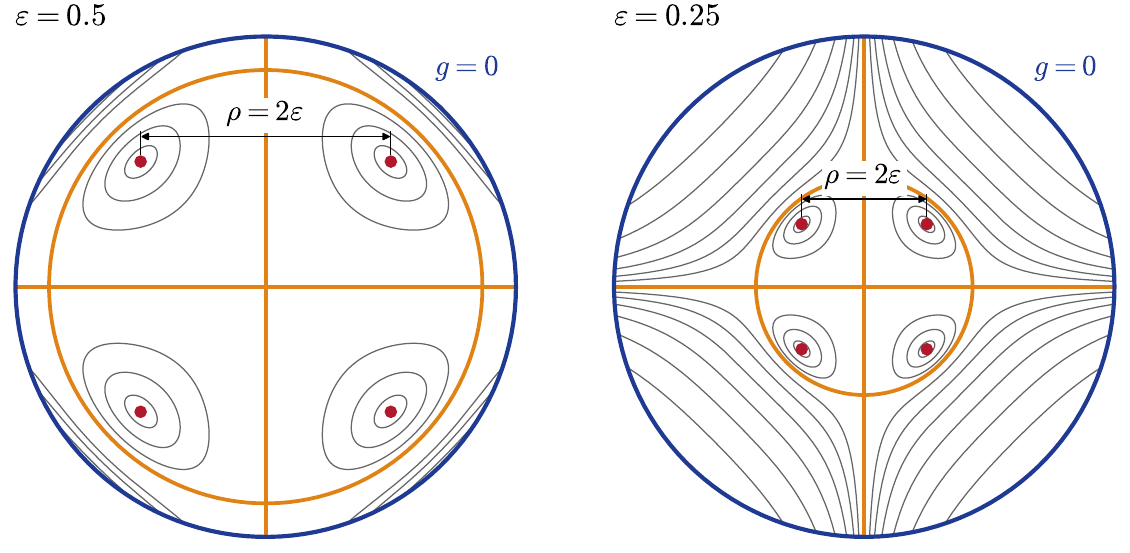}
\caption{Problem~\ref{p10}, level lines of $f^{(\epsilon)}$ on $\cS(g)$ for
$\epsilon=0.5$ and $0.25$. The level set $f^{(\epsilon)}=\epsilon^6$ (orange)
consists of the axes and the circle of radius $\sqrt3\,\epsilon$; it separates
the four zeros $(\pm\epsilon,\pm\epsilon)$.}
\label{fig:motzkin}
\end{figure}

We only analyze problem (P\ref{p10}(a)); the analysis of the remaining problems in this group is similar.
Recall that $M(x,y)=x^4y^2+x^2y^4+1-3x^2y^2$, $g=1-x^2-y^2$, so that
$\cS(g)$ is the unit disc and $\cQ(g)$ is Archimedean. For $0<\epsilon\leq 1/2$ consider the scaled polynomial
\[
    f^{(\epsilon)}(x,y)=\epsilon^6 M(x/\epsilon,y/\epsilon)
    = x^4y^2+x^2y^4-3\epsilon^2x^2y^2+\epsilon^6 .
\]
The zero set is $Z=\{(\pm\epsilon,\pm\epsilon)\}$, so $\#Z=4$ and $\rho=2\epsilon$ (see Conjecture~\ref{conj:qualitative} for the notation), and all zeros
lie in the interior of $\cS(g)$; see Figure~\ref{fig:motzkin}.
Hence $I_z=\varnothing$ and $\mathcal J_z=\{\varnothing\}$ for every $z\in Z$, the
conditions on $\beta_{\mathrm{LICQ}}$ and $\beta_{\mathrm{SC}}$ are empty, and only
$\beta_{\mathrm{SOSC}}$ and $\beta_{\mathrm{slack}}$ remain to be considered. By the chain rule,
$\nabla^2 f^{(\epsilon)}(z)=\epsilon^4\,\nabla^2M(\pm1,\pm1)$, where
$\nabla^2M(\pm 1,\pm 1)=\bigl(\begin{smallmatrix}8&\pm4\\\pm4&8\end{smallmatrix}\bigr)$ has eigenvalues
$12$ and $4$. With
$\norm{f^{(\epsilon)}}_1=2+3\epsilon^2+\epsilon^6$, we get
$\beta_{\mathrm{SOSC}}=4\epsilon^4/(2+3\epsilon^2+\epsilon^6)$,
$\beta_{\mathrm{slack}}=g(z)=1-2\epsilon^2$, and
\[
    \beta_{\mathrm{BHC}}(f^{(\epsilon)};g)=\frac{4\epsilon^4}{2+3\epsilon^2+\epsilon^6},\qquad
    \kappa_{\mathrm{BHC}}(f^{(\epsilon)};g)=\frac{2+3\epsilon^2+\epsilon^6}{4\epsilon^4}
    .
\]
In particular, for $\epsilon>0$, every point of $Z$ is nondegenerate and the BHC hold. However, $\lim_{\epsilon \to 0^+} \kappa_{\mathrm{BHC}}(f^{(\epsilon)};g) = +\infty$. 

The other parameters of Conjecture~\ref{conj:qualitative} behave as follows:
\[
    \#Z=4,\qquad
    \norm{f^{(\epsilon)}}_1=2+3\epsilon^2+\epsilon^6\le 3,\qquad
    \rho=2\epsilon,\qquad
    \gamma\le\frac{f^{(\epsilon)}(1,0)}{u_Z(1,0)}=\frac{\epsilon^6}{(1+4\epsilon^4)^2}.
\]
The degree, the number of zeros and the norm stay bounded, so, according to the conjecture, the
growth of $\sosdeg(f^{(\epsilon)})$ can only be driven by one or more of $\rho^{-1}$,
$\gamma^{-1}$ and $\kappa_{\mathrm{BHC}}$, all of which tend to infinity.

The closed formula also allows us to test whether $\beta_{\mathrm{BHC}}$ can be recovered from
the SDP solution, without prior knowledge of $Z$.
We computed $\beta_{\mathrm{BHC}}$ numerically from the solution of the moment-SOS
relaxation at the order where finite convergence occurs.
The zeros $z\in Z$ were extracted from the flat moment matrix (see e.g. \cite{baldiExactMomentRepresentation2024}, where it is also explained why we are able to recover all minimizers from a generic solution) and refined by a few Newton
steps on the KKT system. The multipliers (if any) were computed from the SOS certificate
$f-f_{\min}=\sigma_0+\sum_i\sigma_i g_i$. The Hessian of the Lagrangian
was evaluated at~$z$ and, independently, recovered from the Gram matrices through
$\nabla^2 L(z)=2\,Dv(z)^{\!\top}Q_0\,Dv(z)+2\sum_{i\notin I_z}g_i(z)\,Dv_i(z)^{\!\top}Q_i\,Dv_i(z)$,
which holds because $Q_0v(z)=0$ and $Q_iv_i(z)=0$ for $i\notin I_z$. 
For $\epsilon=2^{-1},\dots,2^{-5}$ the observed orders of finite convergence are
$\omega=3,4,6,10,18$ (Table~\ref{tab:prob911}), i.e.\ $\operatorname{sosdeg}(f^{(\epsilon)})=2\omega=4+1/\epsilon$ in all cases.

Thus the degree
grows like $\rho^{-1}$ and $\kappa_{\mathrm{BHC}}^{1/4}$, which is consistent with
Conjecture~\ref{conj:qualitative}.

\subsection*{Problem~\ref{p11}}
\begin{figure}[h]
\centering
\includegraphics[width=0.75\linewidth]{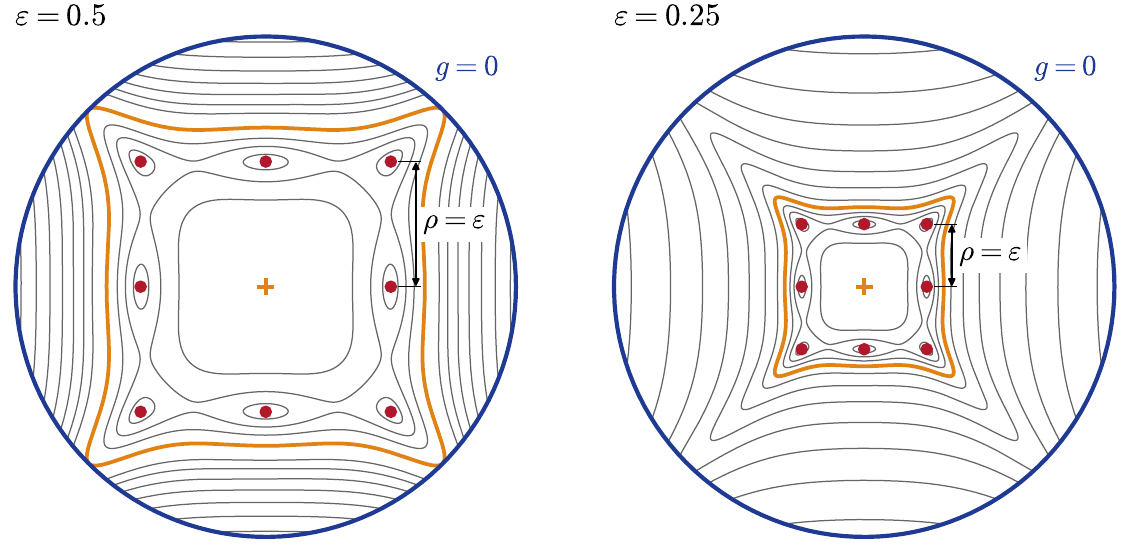}
\caption{Problem~\ref{p11}: level lines of $f^{(\epsilon)}$ on $\cS(g)$ for
$\epsilon=0.5$ and $0.25$, with the eight zeros. The orange curve is the level
$f^{(\epsilon)}=\epsilon^6=f^{(\epsilon)}(0)$.}
\label{fig:robinson}
\end{figure}

We only analyze problem (P\ref{p11}(a)); the analysis of the remaining problems in this group is similar.
Recall that
\[
    R(x,y)=x^6+y^6+1-(x^4y^2+x^4+x^2y^4+y^4+x^2+y^2)+3x^2y^2
\]
and $g=1-x^2-y^2$, so that $\cS(g)$ is the unit disc. The analysis below is analogous to the Motzkin polynomial. For $0<\epsilon\leq 1/2$ consider
\[
    f^{(\epsilon)}(x,y)=\epsilon^6R(x/\epsilon,y/\epsilon)
    =x^6+y^6+\epsilon^6-(x^4y^2+x^2y^4)-\epsilon^2(x^4+y^4)-\epsilon^4(x^2+y^2)
     +3\epsilon^2x^2y^2 .
\]
The zeros of $R$ are $(\pm1,\pm1)$, $(\pm1,0)$ and $(0,\pm1)$, hence
$Z=\epsilon\cdot\{(\pm1,\pm1),(\pm1,0),(0,\pm1)\}$, with $\#Z=8$ and $\rho=\epsilon$, and
$\min_{\cS(g)}f^{(\epsilon)}=0$. All zeros lie in the interior of
$\cS(g)$; see Figure~\ref{fig:robinson}. 
Thus $I_z=\varnothing$, $\mathcal J_z=\{\varnothing\}$, and only $\beta_{\mathrm{SOSC}}$ and
$\beta_{\mathrm{slack}}$ enter in the definition of $\beta_{\mathrm{BHC}}$. By the chain rule,
$\nabla^2f^{(\epsilon)}(\epsilon w)=\epsilon^4\nabla^2R(w)$ for $w\in\{(\pm1,\pm1),(\pm1,0),(0,\pm1)\}$, and
$
    \nabla^2R(1,1)=\bigl(\begin{smallmatrix}8&-4\\-4&8\end{smallmatrix}\bigr),\ 
    \nabla^2R(1,0)=\bigl(\begin{smallmatrix}16&0\\0&2\end{smallmatrix}\bigr),
$
with eigenvalues $\{12,4\}$ and $\{16,2\}$; the remaining zeros follow by symmetry. With $\norm{f^{(\epsilon)}}_1=4+5\epsilon^2+2\epsilon^4+\epsilon^6$,
we get $\beta_{\mathrm{SOSC}}=2\epsilon^4/\norm{f^{(\epsilon)}}_1$,
$\beta_{\mathrm{slack}}=\min_{z\in Z}g(z)=1-2\epsilon^2$, and thus
\[
    \beta_{\mathrm{BHC}}(f^{(\epsilon)};g)=\frac{2\epsilon^4}{4+5\epsilon^2+2\epsilon^4+\epsilon^6},\qquad
    \kappa_{\mathrm{BHC}}(f^{(\epsilon)};g)=\frac{4+5\epsilon^2+2\epsilon^4+\epsilon^6}{2\epsilon^4}.
\]

As for the Motzkin polynomial, the BHC margin $\beta_{\mathrm{BHC}}(f^{(\epsilon)};g)$ tends to zero as
$\epsilon\to0$.

The other parameters of Conjecture~\ref{conj:qualitative} behave as follows:
\[
    \#Z=8,\quad
    \norm{f^{(\epsilon)}}_1=4+5\epsilon^2+2\epsilon^4+\epsilon^6\le 6,\quad
    \rho=\epsilon,\quad
    \gamma\le\frac{\epsilon^2}{4(1+2\epsilon^2)^2(1+\epsilon^4)^2},
\]
where the bound on $\gamma$ is the value of $f^{(\epsilon)}/u_Z$ at the feasible point
$p=\left(\tfrac1{\sqrt2},\tfrac1{\sqrt2}\right)$. This point lies on the diagonal $x=y$, on which
$f^{(\epsilon)}(s,s)=\epsilon^2(s^2-\epsilon^2)^2$, and
$u_Z(p)=4\left(\tfrac12-\epsilon^2\right)^2(1+2\epsilon^2)^2(1+\epsilon^4)^2$.
Hence $\gamma=O(\epsilon^2)$, and it is straightforward to show that this rate is asymptotically exact. 

The same values of $\beta_{\mathrm{BHC}}$ and $\kappa_{\mathrm{BHC}}$ are obtained for the unnormalized
$R^{(\epsilon)}=R(x/\epsilon,y/\epsilon)$, whose Hessian at the zeros and norm are those
of $f^{(\epsilon)}$ multiplied by $\epsilon^{-6}$.

We also computed $\beta_{\mathrm{BHC}}$ numerically from the moment-SOS relaxation at the order of
finite convergence, as described for the Motzkin polynomial. For
$\epsilon=2^{-1},\dots,2^{-4}$ the computed values agree with the closed formula above.
For $\epsilon=2^{-1},\dots,2^{-5}$ the observed degrees of finite convergence are
$\sosdeg(f^{(\epsilon)})=8,10,14,22,38$, i.e.\ $6+1/\epsilon$ in all cases. The growth is thus
the same as for the Motzkin polynomial, as are the rates of $\kappa_{\mathrm{BHC}}$ and
$\rho^{-1}$, whereas the rates of $\gamma^{-1}$ differ.

\subsection*{Problem \ref{p12}}
\begin{figure}[h]
\centering
\includegraphics[width=0.5\linewidth]{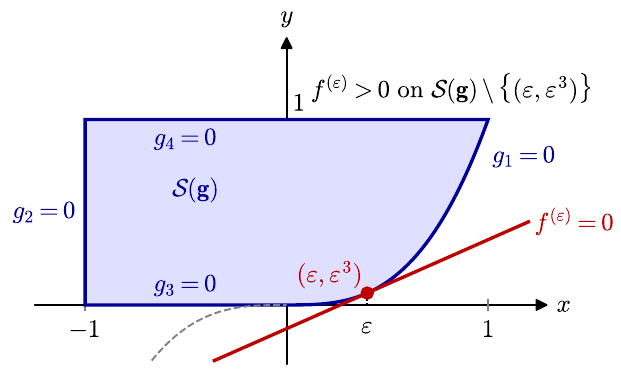}
\caption{Problem \ref{p12}, feasible set and objective function.}
\label{fig:tangent}
\end{figure}

In this problem
$\cS(\vb g)=\{(x,y)\colon x\ge-1,\ \max\{x^3,0\}\le y\le1\}$ and we minimize the function  
$f^{(\epsilon)}=y-3\epsilon^2x+2\epsilon^3$ for $0<\epsilon\leq 1/2$.
The quadratic module is Archimedean, since
$3-x^2=g_1+g_4+(x-1)^2g_2+g_2$ and $1-y^2=y^2g_4+(1-y)^2g_3+g_4$.
The line $y=3\epsilon^2x-2\epsilon^3$ is the tangent to the curve $y=x^3$ at
$x=\epsilon$;
see Figure~\ref{fig:tangent}.
We have $f^{(\epsilon)}=g_1+(x-\epsilon)^2(x+2\epsilon)\ge0$ on 
$\cS(\vb g)$ with
$x\ge0$, with equality only at $z=(\epsilon,\epsilon^3)$,
so $\#Z=1$. For $x\le 0$ we have $f^{(\epsilon)}=y-3\epsilon^2x+2\epsilon^3\ge 2\epsilon^3>0$, since $y\ge0$ on $S(\mathbf g)$. At $z$ only $g_1$ is active, so $I_z=\{1\}$, $\mathcal J_z=\{\{1\}\}$, and
\[
    \nabla f^{(\epsilon)}(z)=\nabla g_1(z)=(-3\epsilon^2,1)^{\!\top},\qquad \lambda_1=1 .
\]
The Lagrangian is $L=f^{(\epsilon)}-g_1=x^3-3\epsilon^2x+2\epsilon^3$, with
$\nabla^2L(z)=\mathrm{diag}(6\epsilon,0)$. The tangent line to $g_1=0$ at $z$ is spanned by the unit vector
$(1,3\epsilon^2)/\sqrt{1+9\epsilon^4}$, and $\norm{f^{(\epsilon)}}_1=1+3\epsilon^2+2\epsilon^3$.
We therefore obtain
\[
    \beta_{\mathrm{LICQ}}=\sqrt{1+9\epsilon^4},\qquad
    \beta_{\mathrm{SC}}=\frac{1}{\norm{f^{(\epsilon)}}_1},\qquad
    \beta_{\mathrm{SOSC}}=\frac{6\epsilon}{(1+9\epsilon^4)\norm{f^{(\epsilon)}}_1},
\]
and, since the inactive constraints take the values $g_2(z)=1+\epsilon$, $g_3(z)=\epsilon^3$ and
$g_4(z)=1-\epsilon^3$,
\[
    \beta_{\mathrm{slack}}=\min\{1+\epsilon,\ \epsilon^3,\ 1-\epsilon^3\}=\epsilon^3. 
\]
Hence
\[
    \beta_{\mathrm{BHC}}(f^{(\epsilon)};\vb g)=\epsilon^3,\qquad
    \kappa_{\mathrm{BHC}}(f^{(\epsilon)};\vb g)=\epsilon^{-3}.
\]

As in the previous example we have $\beta_{\mathrm{BHC}}\to0$. 

The remaining parameters of Conjecture~\ref{conj:qualitative} are
\[
    \#Z=1,\qquad
    \norm{f^{(\epsilon)}}_1=1+3\epsilon^2+2\epsilon^3\le 2,\qquad
    \gamma\le\frac{f^{(\epsilon)}(-1,0)}{u_Z(-1,0)}
    =\frac{3\epsilon^2+2\epsilon^3}{(1+\epsilon)^2+\epsilon^6}\approx3\epsilon^2 .
\]
There is only one zero, so $\rho$ plays no role, and the norm of $f^{(\epsilon)}$ stays bounded.

This example therefore tests the conjecture in a regime where $\#Z$, $\norm{f}_1$ and $\rho$
are all harmless, and the growth of $\sosdeg(f^{(\epsilon)})$ can only come from
$\kappa_{\mathrm{BHC}}=\epsilon^{-3}$ and $\gamma^{-1}\approx\epsilon^{-2}$.

\subsection*{Problem \ref{p13}}
Recall that $g_1=x$, $g_2=y$, $g_3=1-x^2-y^2$, so that $\cS(\vb g)$ is the quarter disc and
$\cQ(\vb g)$ is Archimedean. For $0<\epsilon\le1$ we consider the objective function
\[
    f^{(\epsilon)}=xy+x^3+y^3+\epsilon(x+y).
\]
Clearly, $f^{(\epsilon)}\ge0$ on $\cS(\vb g)$, with the single zero $z=(0,0)$, so $\#Z=1$.
At $z$ the constraints $g_1$ and $g_2$ are active, $g_3(z)=1$, and
\[
    \nabla f^{(\epsilon)}(z)=(\epsilon,\epsilon)^{\!\top}
    =\epsilon\,\nabla g_1(z)+\epsilon\,\nabla g_2(z).
\]
Since $\nabla f^{(\epsilon)}(z)$ is not parallel to $\nabla g_1(z)$ or $\nabla g_2(z)$, the
only admissible choice is $J=I_z=\{1,2\}$, i.e.\ $\mathcal J_z=\{\{1,2\}\}$, with multipliers $\lambda_1=\lambda_2=\epsilon$.
The active gradients form the identity matrix, and the orthogonal complement of their span is
$\{0\}$, so the second-order condition is void. With
$\norm{f^{(\epsilon)}}_1=3+2\epsilon$, we get
\[
    \beta_{\mathrm{LICQ}}=1,\qquad
    \beta_{\mathrm{SC}}=\frac{\epsilon}{3+2\epsilon},\qquad
    \beta_{\mathrm{slack}}=g_3(z)=1,
\]
and thus
$$
    \beta_{\mathrm{BHC}}(f^{(\epsilon)};\vb g)=\frac{\epsilon}{3+2\epsilon},\quad
    \kappa_{\mathrm{BHC}}(f^{(\epsilon)};\vb g)=\frac{3+2\epsilon}{\epsilon}.
$$
\begin{figure}[h]
\centering
\includegraphics[width=0.95\linewidth]{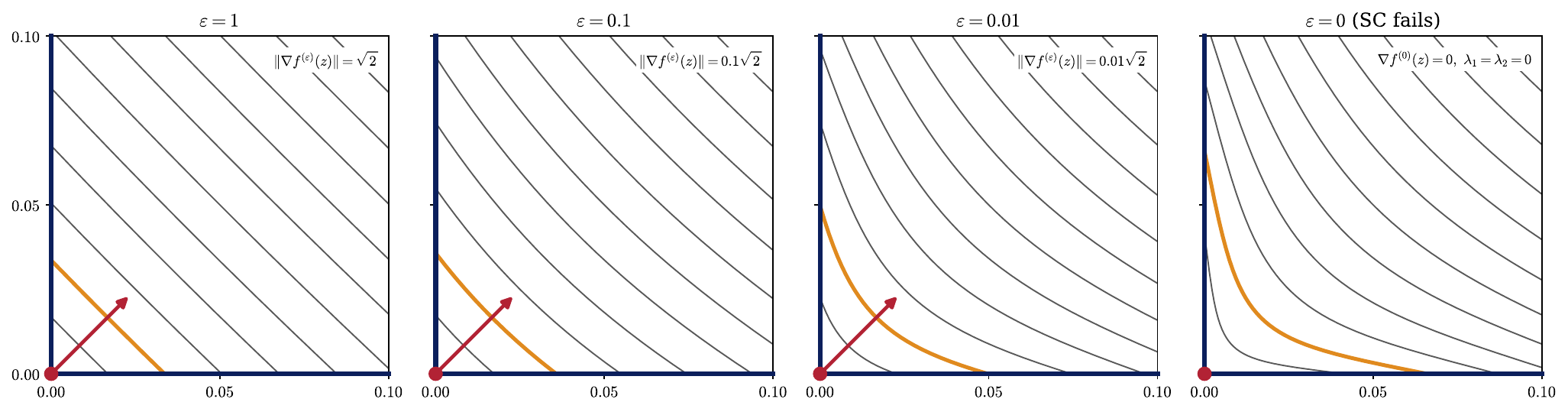}
\caption{Problem \ref{p13}: level lines of $f^{(\epsilon)}$ near $z=(0,0)$ for
$\epsilon=1,0.1,0.01,0$. Active constraints in blue; for $\epsilon>0$, the arrow depicts the direction of
$\nabla f^{(\epsilon)}(z)$.}
\label{fig:contours}
\end{figure}

The remaining parameters of Conjecture~\ref{conj:qualitative} are
\[
    \#Z=1,\qquad
    \norm{f^{(\epsilon)}}_1=3+2\epsilon\le5,\qquad
    2^{3/4}\sqrt{\epsilon}\;\le\;\gamma\;\le\;2\sqrt{\epsilon}.
\]
For the bounds on $\gamma$, write $\mathfrak{r}^2=x^2+y^2=u_Z(x,y)$. On $\cS(\vb g)$ we have
$x+y\ge \mathfrak{r}$ and $x^3+y^3\ge \mathfrak{r}^3/\sqrt2$, hence
$f^{(\epsilon)}/\mathfrak{r}^2\ge \mathfrak{r}/\sqrt2+\epsilon/\mathfrak{r}\ge2^{3/4}\sqrt{\epsilon}$. Along the $x$-axis,
$f^{(\epsilon)}/\mathfrak{r}^2=\mathfrak{r}+\epsilon/r$, which equals $2\sqrt\epsilon$ at $\mathfrak{r}=\sqrt\epsilon$.
Thus $\kappa_{\mathrm{BHC}}\approx 3\epsilon^{-1}$ and $\gamma^{-1}\approx\epsilon^{-1/2}$ are
the only parameters that grow. In this example, $\beta_{\mathrm{SC}}$ is the only component of $\beta_{\mathrm{BHC}}$ that degenerates.

\subsection*{Problem~\ref{p14}} 
\begin{figure}[h]
\centering
\includegraphics[width=0.95\linewidth]{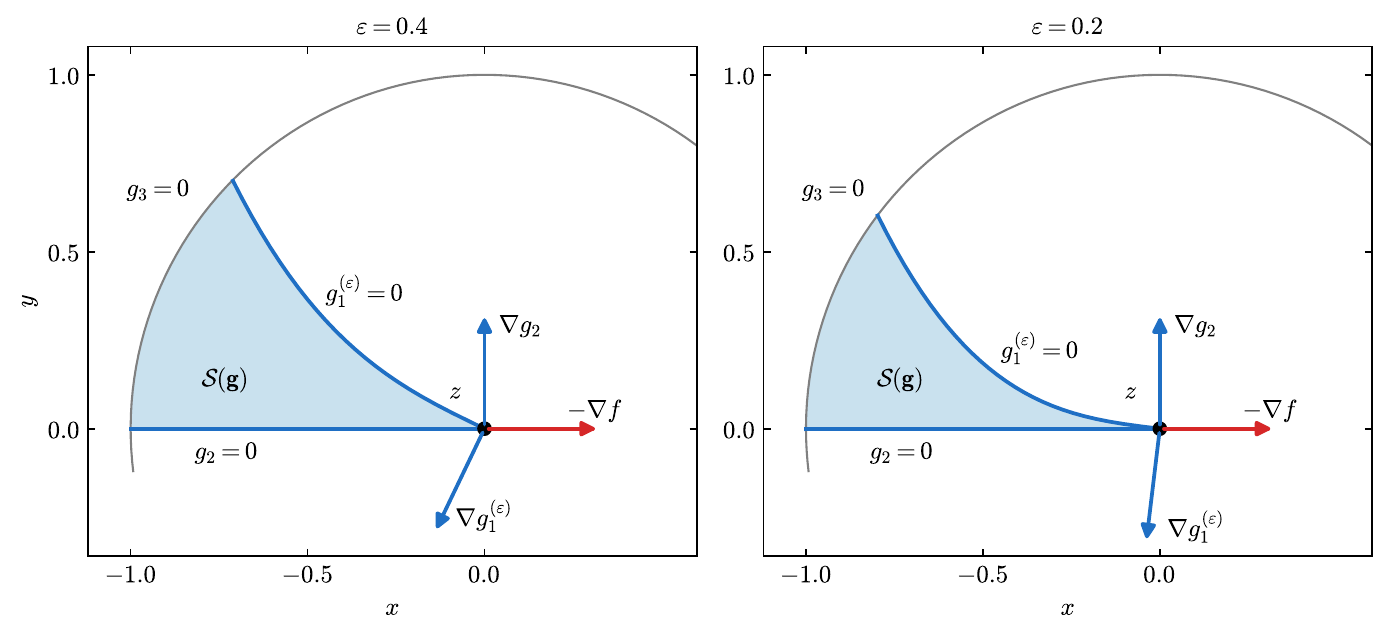}
\caption{Problem~\ref{p14}, $\epsilon=0.4$ and $0.2$: as $\epsilon\to0$, the active
gradients at $z=(0,0)$ become nearly opposite.}
\label{fig:region}
\end{figure}

In this problem the parameter enters only through the constraints.
The set $\cS(\vb{g}^{(\epsilon)})$ is shown in Figure~\ref{fig:region}. For
$0<\epsilon\le1/2$ the unique minimizer is $z=(0,0)$ with optimal value $0$. Thus
$Z=\{z\}$, $\#Z=1$ and $\norm{f}_1=1$. At $z$, the constraints $g_1^{(\epsilon)}$ and $g_2$
are active. From
\[
    \nabla f(z)=(-1,0)^{\!\top}
    =\lambda_1(-3\epsilon^2,-1)^{\!\top}+\lambda_2(0,1)^{\!\top}
\]
we get $\lambda_1=\lambda_2=1/(3\epsilon^2)$. Since $\nabla f(z)$ is not parallel
to either gradient, the only admissible choice is $J=\{1,2\}$, i.e., $\mathcal J_z=\{\{1,2\}\}$, and the second-order condition is empty. For $A=[\nabla g_1^{(\epsilon)}(z)\ \nabla g_2(z)]$,
$A^{\!\top}\!A$ has trace $2+9\epsilon^4$, so its eigenvalues are the
roots of $\mu^2-(2+9\epsilon^4)\mu+9\epsilon^4=0$. As $\beta_{\mathrm{LICQ}}$ is the smallest singular value of $A$, i.e., the square root of the smaller eigenvalue, we get
\[
    \beta_{\mathrm{LICQ}}=\left(\frac{2+9\epsilon^4-\sqrt{4+81\epsilon^8}}{2}\right)^{1/2}
    \approx\tfrac{3}{\sqrt2}\,\epsilon^2,\qquad
    \beta_{\mathrm{SC}}=\frac{1}{3\epsilon^2},\qquad
    \beta_{\mathrm{slack}}=1,
\]
and
\[
    \beta_{\mathrm{BHC}}(f;\vb{g}^{(\epsilon)})=\beta_{\mathrm{LICQ}},\qquad
    \kappa_{\mathrm{BHC}}(f;\vb{g}^{(\epsilon)})\approx\tfrac{\sqrt2}{3}\,\epsilon^{-2}
    \qquad(0<\epsilon\le1/2).
\]

Here the degeneracy comes from the constraint qualification alone. 
In the limit we get $\nabla g_1^{(\epsilon)}(0,0)=-\nabla g_2(0,0)=(0,-1)^{\!\top}$,
and $\nabla f(z)=(-1,0)^{\!\top}$ is not in their span. So both LICQ and MFCQ fail and no admissible $J$ exists; the BHC
fail, although the zero $z=(0,0)$ is still isolated.

Moreover, if $f=\sigma_0+\sum_i\sigma_ig_i$ with $\sigma_i$ SOS, then differentiating at the zero
$z$ gives $\nabla f(z)=\sum_{i\in I_z}\sigma_i(z)\nabla g_i(z)$. For $\epsilon=0$ this is
impossible, as shown above, hence $f\notin\cQ(\vb g)$. For $\epsilon>0$, every certificate
satisfies $\sigma_1(z)=\sigma_2(z)=1/(3\epsilon^2)$, so the coefficients of $\sigma_1$ and
$\sigma_2$ blow up at least like~$\epsilon^{-2}$.

The remaining parameters of Conjecture~\ref{conj:qualitative} stay bounded:
\[
    \#Z=1,\qquad \norm{f}_1=1,\qquad \tfrac15\le\gamma\le1.
\]
Indeed, with $t=-x\in[0,1]$, every feasible point satisfies $0\le y\le t(t^2+3\epsilon^2)\le2t$,
hence $u_Z\le5t^2$ and $f/u_Z\ge1/(5t)\ge1/5$. The upper bound is the value at
$(-1,0)$. This example therefore isolates the role of $\beta_{\mathrm{LICQ}}$ in the conjecture.

\section{Why high-precision arithmetic: The trap of standard SDP solvers}\label{sec:hp}
The moment-SOS hierarchy provides a theoretically sound sequence of SDP relaxations
whose optimal values converge to the true polynomial optimization bound as the
relaxation order~$\omega$ increases. In practice, however, these SDPs are solved
by numerical software operating in double-precision floating-point arithmetic
(roughly 15--16 significant digits). As $\omega$ grows, the resulting semidefinite
programs become increasingly large and ill-conditioned, and round-off errors
accumulate inside the solver. The consequence is not merely a loss of a few digits
of accuracy: the computed objective values can depart entirely from the true
moment-SOS bound, while the solver reports a converged, feasible solution. We
illustrate two distinct failure modes on Problem \ref{p1} and Problem \ref{p3} of our collection; for both problems we conjecture closed-form rational solution.

The first failure mode is \emph{stagnation} (Section~\ref{sec:ex5a}): beyond a certain
relaxation order the double-precision iterates cease to track the true bound and
oscillate around a plateau, making it clear that
something has gone wrong.

The second, and far more dangerous, failure mode is \emph{false convergence}
(Section~\ref{sec:ex2a}): the computed values continue to decrease smoothly and
produce a straight line on a log-log plot, mimicking genuine convergence
at a plausible rate. There may be nothing in the output of a standard solver to alert
the user; the error is invisible without an independent high-precision reference.
Throughout this section, \lora extended precision
serves as that reference, detecting a faster convergence rate and the degree to
which double-precision arithmetic can corrupt it.

\subsection{Problem \ref{p1}, stagnation}\label{sec:ex5a}
\begin{figure}[h]
	\centering
	\fbox{\includegraphics[width=0.45\linewidth]{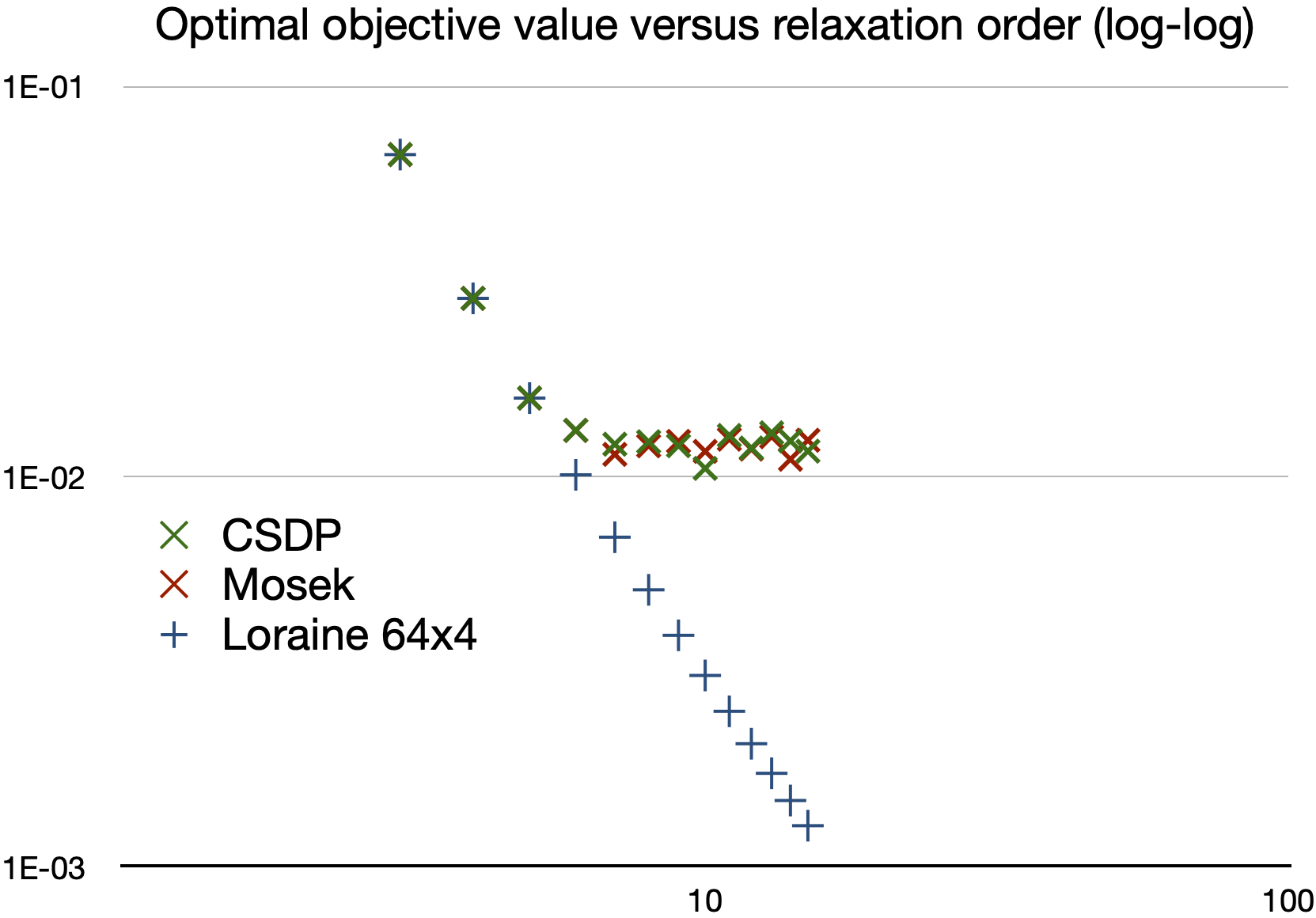}}\ 
	\fbox{\includegraphics[width=0.45\linewidth]{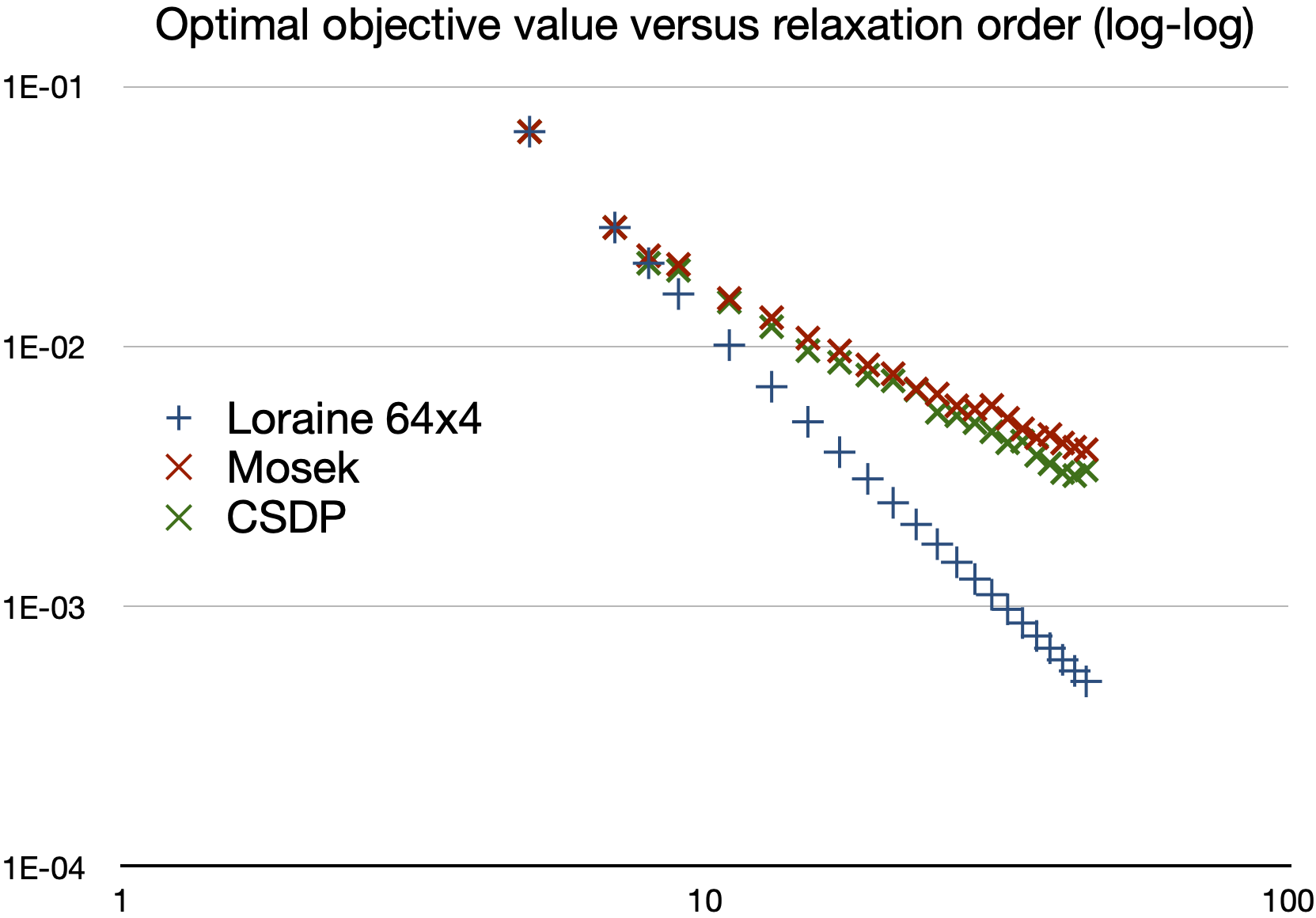}}
	\caption{Problem~\ref{p1} (left) and Problem~\ref{p3} (right): \lora (blue), CSDP (green), MOSEK (red).}
	\label{fig:prob1q}
\end{figure}

Table~\ref{tab:prob1q} compares the values of the objective function obtained by \lora with two standard SDP solvers using double-precision arithmetic. Starting from order 7, the values are increasingly different from those obtained by \lora. We note that CSDP does not claim optimality of the final point and finishes, usually, with the message ``Giving up''. When the final values of the primal and dual objective differ, we give the primal objective.
{\small
	\begin{table}[h]
		\centering
\begin{tabular}{cccccccccc}
			\hline
			relax.~order&
			\lora &	CSDP &	MOSEK\\
			\hline
			2 & $-3.33333333333331\times10^{-1}$	& $-3.3333334\times10^{-1}$ & $-3.33333338\times10^{-1}$ \\
			3 & $-6.66666666666658\times10^{-2}$	& $-6.6666667\times10^{-2}$ & $-6.66666987\times10^{-2}$ \\
			4 & $-2.85714285714281\times10^{-2}$	& $-2.8571430\times10^{-2}$ & $-2.85715096\times10^{-2}$\\
			5 & $-1.58730158730159\times10^{-2}$	& $-1.5880267\times10^{-2}$ & $-1.58730385\times10^{-2}$ \\
			6 & $-1.01010101010101\times10^{-2}$	& $-1.5290535\times10^{-2}$ & $-1.31161250\times10^{-2}$ \\
			7 & $-6.99300699300699\times10^{-3}$	& $-1.3841640\times10^{-2}$ & $-1.13921370\times10^{-2}$\\
			8 & $-5.12820512820512\times10^{-3}$	& $-1.6035223\times10^{-2}$ & $-1.19818214\times10^{-2}$ \\
			9 & $-3.92156862745097\times10^{-3}$	& $-1.3945453\times10^{-2}$ & $-1.22985034\times10^{-2}$ \\
			10 & $-3.09597523219812\times10^{-3}$ & $-1.3785711\times10^{-2}$ & $-1.15962643\times10^{-2}$\\
			11 & $-2.50626566416038\times10^{-3}$ & $-1.5451211\times10^{-2}$ & $-1.24587069\times10^{-2}$\\
			12 & $-2.07039337474118\times10^{-3}$ & $-1.4981110\times10^{-2}$ & $-1.17524830\times10^{-2}$\\
			13 & $-1.73913043478261\times10^{-3}$ & $-1.3961830\times10^{-2}$ & $-1.26436471\times10^{-2}$\\
			14 & $-1.48148148148148\times10^{-3}$ & $-1.4342205\times10^{-2}$ & $-1.10675622\times10^{-2}$\\
			15 & $-1.27713920817166\times10^{-3}$ & $-1.4828418\times10^{-2}$ & $-1.23824734\times10^{-2}$\\
			\hline
		\end{tabular}
		\caption{Problem~\ref{p1}, objective function values computed by \lora, CSDP and MOSEK.}
		\label{tab:prob1q}
	\end{table}
}
The optimal objective values, as a function of the relaxation order, are presented in Figure~\ref{fig:prob1q} (left, in log-log scale). While \lora follows the formula from Section~\ref{sec:sm}, the other solvers oscillate around the value $-1.2\times 10^{-2}$, starting with $\omega=7$.

\subsection{Problem \ref{p3}, false convergence}\label{sec:ex2a}
This example is simpler, but it produces the more dangerous failure mode: rather than stagnating, the standard solvers appear to converge at a convincing rate that is not correct.

Table~\ref{tab:prob3q} again compares \lora with two standard SDP solvers using double-precision arithmetic.
{\small
	\begin{table}[h]
		\centering
\begin{tabular}{cccccccccc}
			\hline
			relax. order&
			\lora &	CSDP &	MOSEK\\
			\hline
			5  & $-6.66666666666665\times10^{-2}$	& $-6.6666665\times10^{-2}$ & $-6.666667120\times10^{-2}$ \\
			7  & $-2.85714285714285\times10^{-2}$	& $-2.8571575\times10^{-2}$ & $-2.857145595\times10^{-2}$ \\
			9  & $-1.58730158730158\times10^{-2}$	& $-1.6443948\times10^{-2}$ & $-2.061130843\times10^{-2}$ \\
			11 & $-1.01010101010099\times10^{-2}$	& $-1.5045083\times10^{-2}$ & $-1.525105066\times10^{-2}$ \\
			13 & $-6.99300699300696\times10^{-3}$	& $-1.1887022\times10^{-2}$ & $-1.287700010\times10^{-2}$ \\
			15 & $-5.12820512820488\times10^{-3}$	& $-9.8845488\times10^{-3}$ & $-1.074716033\times10^{-2}$ \\
			17 & $-3.92156862745087\times10^{-3}$	& $-9.7436858\times10^{-3}$ & $-9.594894697\times10^{-3}$ \\
			19 & $-3.09597523219807\times10^{-3}$	& $-7.5861220\times10^{-3}$ & $-8.477756478\times10^{-3}$ \\
			21 & $-2.50626566416014\times10^{-3}$	& $-6.5825995\times10^{-3}$ & $-7.842024478\times10^{-3}$ \\
			23 & $-2.07039337474112\times10^{-3}$	& $-6.3850272\times10^{-3}$ & $-6.852011689\times10^{-3}$ \\
			25 & $-1.73913043478253\times10^{-3}$	& $-5.6180328\times10^{-3}$ & $-6.554484403\times10^{-3}$ \\
			27 & $-1.48148148148142\times10^{-3}$	& $-5.8250474\times10^{-3}$ & $-5.908416102\times10^{-3}$ \\
			29 & $-1.27713920817352\times10^{-3}$	& $-5.0526583\times10^{-3}$ & $-5.736125871\times10^{-3}$ \\
			31 & $-1.11234705227999\times10^{-3}$	& $-4.9431421\times10^{-3}$ & $-5.928406383\times10^{-3}$ \\
			33 & $-9.77517106549363\times10^{-4}$	& $-4.6317001\times10^{-3}$ & $-5.288256766\times10^{-3}$ \\
			35 & $-8.65800865800866\times10^{-4}$	& $-4.3280039\times10^{-3}$ & $-4.817344048\times10^{-3}$ \\
			37 & $-7.72200772200772\times10^{-4}$	& $-4.2565040\times10^{-3}$ & $-4.457042402\times10^{-3}$ \\
			39 & $-6.93000693000693\times10^{-4}$	& $-4.1192857\times10^{-3}$ & $-4.579474536\times10^{-3}$ \\
			41 & $-6.25390869293308\times10^{-4}$	& $-3.8366255\times10^{-3}$ & $-4.250951871\times10^{-3}$ \\
			43 & $-5.67214974475326\times10^{-4}$	& $-3.6582811\times10^{-3}$ & $-4.094811781\times10^{-3}$ \\
			45 & $-5.16795865633075\times10^{-4}$	& $-3.8973661\times10^{-3}$ & $-4.005727824\times10^{-3}$ \\
			\hline
		\end{tabular}
		\caption{Problem \ref{p3}, objective function values computed by \lora, CSDP and MOSEK.}
		\label{tab:prob3q}
	\end{table}
}

Figure~\ref{fig:prob1q} (right) shows the value of the objective function against the relaxation order. 
At low relaxation orders all three solvers agree closely. At higher orders, MOSEK and CSDP continue to produce smoothly decreasing values, and the decrease looks convincing on a log-log plot. But this is a \emph{false convergence}: the objective values are still moving, but along a numerically corrupted trajectory driven by round-off error, not by the true moment-SOS hierarchy convergence rate. A practitioner relying solely on standard double-precision software would read off a convergence rate from this erroneous slope and have no reason to doubt it. \lora, operating in extended precision, is immune to this problem and exposes the correct convergence rate. The key problem is not that standard solvers stagnate, but it is that \emph{they keep moving in a way that looks entirely plausible, making the error invisible without an independent high-precision reference.}

For a detailed analysis of this phenomenon, see \cite{kocvara2026}.

\section{Acknowledgments}
The idea for this project originated when both authors were part of the Innovative Training
Network \emph{Polynomial Optimization, Efficiency through Moments and Algebra} (POEMA), funded by the European Union Horizon 2020 research and innovation programme under the Marie
Skłodowska-Curie grant agreement No.~813211. We thank all its members, and in particular Didier Henrion and Bernard Mourrain, for stimulating discussions and for the interest in the project.

\subsection*{AI declaration} Claude Opus 5.5 was used to guess the
conjectured formulas for the order of finite convergence in Section~\ref{sec:large_finite} and to derive and check estimates of the parameters in Conjecture~\ref{conj:qualitative} in the examples. It was also used to generate the figures in Section~\ref{sec:large_finite} and to proofread the manuscript (together with ChatGPT 6.2 Astra). The
overall idea for the project and the choice of the examples are solely due to the authors, who
have checked all AI-assisted content and take full responsibility for the manuscript.

\bibliography{convergence_sos}
\end{document}